\documentclass{amsart}

\usepackage{amsmath, amsfonts, amssymb} 
\usepackage{enumerate}
\usepackage{enumitem}
\usepackage{hyperref}
\hypersetup{
  colorlinks   = true, 
  urlcolor     = blue, 
  linkcolor    = blue, 
  citecolor   = red 
}
\usepackage{tikz}
\usepackage{amsthm}
\usepackage{tikz-cd}
\usepackage[noadjust]{cite}

\usepackage[margin=3cm]{geometry}

\newcommand{\C}{\mathbb{C}}
\newcommand{\Q}{\mathbb{Q}}
\newcommand{\Z}{\mathbb{Z}}
\newcommand{\N}{\mathbb{N}}
\newcommand{\G}{\mathbb{G}}
\newcommand{\A}{\mathbb{A}}
\newcommand{\bbS}{\mathbb{S}}

\DeclareMathOperator{\Perf}{Perf}

\DeclareMathOperator{\Hom}{Hom}
\DeclareMathOperator{\Ext}{Ext}
\DeclareMathOperator{\thick}{thick}
\DeclareMathOperator{\Gr}{Gr}

\newcommand{\mc}[1]{\mathcal{#1}}
\newcommand{\mcC}{\mathcal{C}}
\newcommand{\mcX}{\mathcal{X}}
\newcommand{\mcL}{\mathcal{L}}
\newcommand{\mcV}{\mathcal{V}}
\newcommand{\mcE}{\mathcal{E}}
\newcommand{\mcF}{\mathcal{F}}
\newcommand{\mcG}{\mathcal{G}}
\newcommand{\mcH}{\mathcal{H}}
\newcommand{\mcS}{\mathcal{S}}
\newcommand{\mcQ}{\mathcal{Q}}
\newcommand{\mcO}{\mathcal{O}}

\newcommand{\lra}{\longrightarrow}

\DeclareMathOperator{\Sym}{Sym}
\DeclareMathOperator{\Rep}{Rep}
\DeclareMathOperator{\fd}{fd}
\DeclareMathOperator{\rank}{rank}
\DeclareMathOperator{\id}{id}
\DeclareMathOperator{\pr}{pr}
\DeclareMathOperator{\loc}{loc}
\DeclareMathOperator{\Ind}{Ind}
\DeclareMathOperator{\pt}{pt}

\DeclareMathOperator{\res}{res}
\DeclareMathOperator{\GL}{GL}
\DeclareMathOperator{\poly}{poly}
\newcommand{\abs}[1]{\left\lvert #1 \right\rvert}
\newcommand\mapsfrom{\mathrel{\reflectbox{\ensuremath{\mapsto}}}}
\newcommand{\BGL}{B\!\GL}

\newtheorem{theorem}{Theorem}[section]
\newtheorem{mainthm}{Theorem}

\newtheorem{mainconj}[mainthm]{Conjecture}
\newtheorem{cor}[theorem]{Corollary}
\newtheorem{lem}[theorem]{Lemma}

\newtheorem{prop}[theorem]{Proposition}

\theoremstyle{definition}
\newtheorem{definition}[theorem]{Definition}
\newtheorem{example}[theorem]{Example}
\newtheorem{remark}[theorem]{Remark}

\author{Mikhail Khovanov}
\address{Department of Mathematics, Johns Hopkins University, Baltimore, MD 21218, USA}
\email{\href{mailto:khovanov@jhu.edu}{khovanov@jhu.edu}}

\author{Colton Sandvik}
\address{Department of Mathematics, Johns Hopkins University, Baltimore, MD 21218, USA}
\email{\href{mailto:csandvi1@jhu.edu}{csandvi1@jhu.edu}}

\title{A categorification of cohomological Hall algebras}


\begin{document}

\begin{abstract}
 Given a finite quiver $Q$, Kontsevich and Soibelman constructed the cohomological Hall algebra on the cohomology of the stack of representations of $Q$.
    We construct a monoidal categorification of the CoHA in the case of an acyclic quiver which we call the polynomial Hall category. Our construction is motivated by the observation that the cohomological Hall algebra naturally embeds, as an abelian group, into the $K$-theoretic Hall algebra. The principal construction is a categorification of this observation, where we define the polynomial Hall category as a subcategory of the categorical Hall algebra defined by Pădurariu. The monoidal structure on the polynomial Hall category is obtained by twisting the usual convolution in the categorical Hall category by a determinant line bundle. As an application, for acyclic quivers, we give a categorical construction of a PBW basis for CoHAs and an integral presentation by generators and relations.
\end{abstract}

\maketitle

\section{Introduction}

        Let $Q = (Q_0, Q_1)$ be a finite quiver with vertex set $Q_0$ and arrow set $Q_1$.  For each dimension vector $d \in \N^{Q_0}$, define
        \begin{equation}\label{eq_V_G_R} V_i = \C^{d_i}, \qquad G_d = \prod_{i \in Q_0} \GL (V_i), \quad\text{and}\quad R_d = \bigoplus_{h : i \to j} \Hom_{\C} (V_{i} , V_{j}).  
        \end{equation}
        The algebraic group $G_d$ acts on $R_d$ by change of basis, and so we can consider the quotient stack $\mcX_d = [R_d/G_d]$. In other words, $\mcX_d$ is the moduli stack of $d$-dimensional representations of $Q$. The \emph{cohomological Hall algebra} (CoHA) associated with $Q$ is the $\N^{Q_0}$-graded ring 
        \[ \mcH_Q = \bigoplus_d H^* (\mcX_d; \Z) \]
        equipped with the integral shuffle product. The stack $\mcX_d$ is homotopy equivalent to $BG_d$ and, in particular, its cohomology only depends on the vertices of $Q$. As a result, $H^* (\mcX_d; \Z) \cong H^* (BG_d; \Z)$ naturally identifies with the group of polynomial characters of $G_d$, denoted $R_{\poly} (G_d)$.  
        The shuffle product also depends on the arrows of $Q$. 
        These algebras were introduced by Kontsevich and Soibelman~\cite{KoSo} as a potential model for the algebra of BPS states in string theory. 

        By instead taking $K$-theory of $\mcX_d$, one can form the \emph{$K$-theoretic Hall algebra} (KHA) $\mcH_Q^K$. Both the $K$-theoretic and cohomological Hall algebras of quivers have been widely studied. The KHA has a natural categorification by perfect complexes on $\mcX_d$ as introduced in work of Pădurariu~\cite{Padu1, Padu2}. 
        In this work, we propose a categorification of the \emph{Cohomological Hall Algebra} (CoHA).
        The basic principle is to lift the natural embedding 
        \begin{equation}\label{eq:embedding_of_cohom}
            H^* (\mcX_d; \Z) \cong R_{\poly} (G_d) \hookrightarrow R (G_d) \cong K_0 (\mcX_d)
        \end{equation}
        of cohomology into K-theory to distinguish a subcategory of the perfect complexes on $\mcX_d$ called the \emph{polynomial perfect complexes}.
        The main difficulty is that \eqref{eq:embedding_of_cohom} does not extend to a ring homomorphism from the CoHA to the KHA. In order to have the monoidal structure on perfect complexes match the CoHA, we twist the notion of Hall convolution by a line bundle. 
        
        Write $\epsilon_i$ for the $i$th unit dimension vector. The summand of $\mcH_Q$ of degree $\epsilon_i$ is
        \[ \mcH_{\epsilon_i} = H^* (\mcX_{\epsilon_i}; \Z) \cong H^* (\BGL_1; \Z) \cong \Z [x_i], \]
        where $x_i = c_1 (\mcV_i)$ is the first Chern class of the tautological line bundle $\mcV_i$ on $\mcX_{\epsilon_i}$.
        Write $u_{i,r} = c_1 (\mcV_i)^r \in H^{2r} (\mcX_{\epsilon_i})$ for the $r$th cup power of $x_i$, where $r \geq 0$.
    
        Let $\lambda = (\lambda^{(i)})$ be a collection of partitions indexed by $Q_0$ such that $\ell (\lambda^{(i)}) \leq d_i$.
        Consider the vector bundle on $\mcX_d$
        \[ \mcE_{\lambda} = \bigotimes_{i \in Q_0} \bbS_{\lambda^{(i)}} \mcV_i ,\]
        where $\bbS_{\lambda^{(i)}}$ is the Schur functor on vector bundles, and $\mcV_i$ is the tautological bundle on $\mcX_d$ corresponding to $V_i$.
        As $\lambda$ varies, these bundles generate the thick subcategory of perfect complexes on $\mcX_d$,
        \[ \mcC_{d} = \thick_{\Perf (\mcX_d)} \{ \mcE_{\lambda} : \ell (\lambda^{(i)} ) \leq d_i \}. \]
        This is an idempotent-complete triangulated category. The main categorical player of the paper will be the direct sum of these categories over all dimension vectors,
        \[ \mcC_Q = \bigoplus_{d \in \N^{Q_0} } \mcC_{d}. \]
        We call $\mcC_Q$ the \emph{polynomial Hall category}.
        For $i \in Q_0$ and $r \geq 0$, the $r$th tensor power of the tautological line bundle on $\mcX_{\epsilon_i}$ gives a prototypical object in $\mcC_Q$,
        \[ E_{i,r} = \mcV_i^{\otimes r}. \]
        In Section~\ref{subsec:convolution}, we equip $\mcC_Q$ with a monoidal structure $\star$ by introducing a line bundle twist to Hall convolution. We call the resulting bifunctor \emph{twisted Hall convolution}.
    
        \begin{mainthm}\label{thm:main}
            Let $Q$ be a finite quiver. There is a split injection of $\N^{Q_0}$-graded rings
            \[\Phi : \mcH_Q \hookrightarrow K_0 (\mcC_Q), \qquad u_{i,r} \mapsto [E_{i,r}].\]
            Moreover, when $Q$ is acyclic (as an oriented graph), $\Phi$ is an isomorphism.
        \end{mainthm}
    
        \begin{mainconj}
            The morphism of rings $\Phi$ is an isomorphism for any finite quiver. This is equivalent to the statement that the Schur bundle classes $[\mcE_{\lambda}]$ form a $\Z$-basis of $K_0 (\mcC_d)$ for every $d\in \N^{Q_0}$.  
        \end{mainconj}
    
        For acyclic quivers, the theorem gives an idempotent-complete triangulated monoidal categorification of the cohomological Hall algebra $\mcH_Q$. 
        With this categorification in mind, one can ask how relations in the CoHA lift to relations in the polynomial Hall category. 
        Assume now that $Q$ is acyclic and fix a total order $<$ on the vertices refining the partial order defined by the quiver.
        In this case, it is well-known that the CoHA admits a presentation with generators $u_{i,r}$ for $i \in Q_0$ and $r \geq 0$, subject to the relations
        \begin{align*}
            u_{i,r}^2 &= 0,  \\
            u_{i,r} u_{i,s} &= -u_{i,s} u_{i,r} & (r < s), \\
            u_{i,r} u_{j,s} &= \sum_{m =0}^{a_{ij}} (-1)^m \binom{a_{ij}}{m} u_{j,s+a_{ij}-m} u_{i,r+m} & (i < j),
        \end{align*}
        where $a_{ij}$ is the number of arrows $i \to j$. We give a proof of this presentation using our categorification in Corollary~\ref{cor:presentation}.
        In the course of proving this presentation, we observe that the Schur bundles $\mcE_{\lambda}$ give a categorical lift of a PBW basis for the CoHA (see Proposition~\ref{prop:cat_PBW}).
        
        \begin{mainthm}\label{thm:cat_vertex_and_edge_relations}
            Let $Q$ be a finite acyclic quiver.
            \begin{enumerate}
                \item For every $i \in Q_0$ and $r \geq 0$, we have $E_{i,r} \star E_{i,r} = 0$. For $0 \leq r < s$, we have
                \[ E_{i,s} \star E_{i,r} \cong (E_{i,r} \star E_{i,s})[-1].\]
                \item For $i < j$, let $M_{ij}$ be the vector space with basis indexed by the arrows $i \to j$, and write $a = \dim M_{ij}$. For each $r,s\ge 0$,  there is an exact sequence of coherent sheaves 
                \[ 0 \to K_a \to \ldots \to K_1 \to K_0 \to E_{i,r} \star E_{j,s} \to 0, \]
                where 
                \[ K_k = \bigwedge^k M_{ij}^{\vee} \otimes (E_{j,s+a-k} \star E_{i,r+k}). \]
            \end{enumerate}
        \end{mainthm}
        
        \begin{remark}\label{rem:edge_relation_single_edge}
            When there is a single arrow $i\to j$ between distinct vertices $i,j$, the exact sequence is  
            \[
           0  \to E_{j,s} \star E_{i,r+1} \to E_{j,s+1} \star E_{i,r} \to E_{i,r} \star E_{j,s} \to 0.
            \]
            If there are no arrows between distinct vertices $i$ and $j$, the exact sequence reduces to an isomorphism 
            \[
            E_{j,s} \star E_{i,r} \cong E_{i,r} \star E_{j,s}.  
            \]
        \end{remark}
        
        Let $H_Q^+$ be the positive Heisenberg monoid which consists of symbols $u^d c^N$ with $d \in \N^{Q_0}$ and $N \in \N$, as defined in Section \ref{subsec:heisenberg}. 
        This monoid is generally noncommutative. As shown in \cite{KoSo}, the CoHA $\mcH_Q$ is an $H_Q^+$-graded ring. 
           
        \vspace{0.07in} 

        Part of the authors' motivation for categorifying CoHAs was to create examples of monoidal categories graded by a noncommutative group or monoid.
        Such monoidal categories rarely occur in nature. It is more common, but still rare, to find noncommutatively graded algebras or differential graded (dg) algebras (in the latter case, degree of the differential is a central element). 
        R.~Lipshitz pointed out to one of us several years ago that gradings by Heisenberg groups naturally appear in bordered Heegaard Floer theory~\cite{LOT1,LOT2}. Namely, to a closed (or once-punctured) oriented surface $S$, bordered Heegaard Floer theory associates a dg algebra  graded  by the integral Heisenberg group $G_S$ of $S$. The latter is the central extension $1 \to \Z\lambda \to G_S \to H_1(S;\Z) \to 1$ with the commutator $[g,h] = \lambda^{2([g]\cap [h])} $ determined by the intersection form on the surface $S$. Its triangulated category of modules is $G_S$-graded. Cohomological Hall algebras are also graded by Heisenberg-like noncommutative groups (or by positive submonoids in the latter)~\cite{KoSo,GaKh}. Noncommutative gradings appear in the extension of the Ozsv\'ath-Rasmussen-Szab\'o's odd Khovanov homology~\cite{ORS} to tangles, which also requires quasi-associative algebras~\cite{NaPu}.  
        
        \vspace{0.07in} 
            
        Our third main theorem is that the Heisenberg grading of the CoHA lifts to the polynomial Hall category.
    
        \begin{mainthm}\label{thm:heisenberg}
            Let $Q$ be any finite quiver.
            There is a direct sum decomposition of the polynomial Hall category 
            \[ \mcC_Q = \bigoplus_{g \in H_Q^+} \mcC_g \]
            such that $\mcC_g \star \mcC_h \subseteq \mcC_{gh}$, where $gh$ is the product in $H_Q^+$. Moreover, the ring homomorphism $\Phi$ from Theorem~\ref{thm:main} is $H_Q^+$-graded.
        \end{mainthm}

\subsection{Relation with Other Categorifications}\label{subsec:connections}
    
        One can equip $\bigoplus_d \Perf (\mcX_d)$ with a monoidal structure $\star_K$ given by push-pull along the Hall correspondence.
        This is a special case of the \emph{categorical Hall algebras} studied by Pădurariu~\cite{Padu1,Padu2}, obtained by considering graded matrix factorizations with zero potential. The corresponding Grothendieck ring is called the $K$-theoretic Hall algebra $\mcH_Q^K$ \cite[Theorem 3.3]{Padu1}.
        As an abelian group, the $K$-theory of $\mcX_d$ is isomorphic to the representation ring of $G_d$,
        \[ K_0 (\mcX_d) \cong R (G_d). \]
        The cohomology ring of $\mcX_d$ identifies with the subring of $R(G_d)$ generated by polynomial representations, 
        \[ H^* (\mcX_d) \cong R_{\poly} (G_d). \]
        The resulting inclusion of abelian groups
        \[ \mcH_Q \hookrightarrow \mcH_Q^K \]
        is generally not a ring homomorphism. For example, take $Q$ to be the $A_1$ quiver and let $E_0 = \mcO_{\mcX_1}$. Then the two different Hall convolutions give
        \[ E_0 \star_K E_0 \cong \mcO_{\mcX_2} \qquad\text{and}\qquad E_0 \star E_0 = 0. \]
        This inclusion motivates our definition of $\mcC_d$ as the subcategory consisting of \emph{polynomial complexes} in $\Perf (\mcX_d)$.

        \vspace{0.07in}
        
        Cautis~\cite{Cau} has constructed an abelian categorification of the preprojective $K$-theoretic Hall algebras of Varagnolo and Vasserot~\cite{VV}.
        Recall that the derived preprojective stack associated with $Q$ and dimension vector $d$ is the cotangent stack $T^* \mcX_d$.
        After introducing additional torus equivariance, dimension reduction identifies the derived categories of equivariant coherent sheaves on $T^* \mcX_d$ and on the shifted tangent stack $T [-1] \mcX_d$ (see \cite[\S 1.1]{Cau}).
        The latter parametrizes pairs $(V, \varphi)$, where $V$ is a $d$-dimensional representation of $Q$ and $\varphi$ is an endomorphism of $V$.
        Cautis then restricts to the locus where $\varphi$ is nilpotent and equips the bounded derived category of equivariant coherent sheaves with a Koszul-perverse $t$-structure. Hall convolution is $t$-exact with respect to this $t$-structure and makes the direct sum of these perverse hearts into a monoidal abelian category. 
    
        Observe that the zero section $\mcX_d \hookrightarrow T[-1] \mcX_d$ lies in the nilpotent locus. As S. Cautis pointed out to the first author, one can heuristically view the categorical Hall algebra as a $q \to 0$ limit of his construction, where $q$ records the grading coming from scaling the fibers. The main distinction in our construction is twisting by a particular line bundle in the definition of the monoidal structure, which ensures the particular relations (see Theorem~\ref{thm:cat_vertex_and_edge_relations}) satisfied by the cohomological Hall algebra and the lift of the $H_Q^+$-grading.
        Interestingly, provided $Q$ has a vertex without loops, $\mcC_Q$ does not admit a bounded $t$-structure whose heart is closed under twisted Hall convolution (see Corollary~\ref{cor:hearts_cannot_exist}).

        \vspace{0.07in}

        Diaconescu, Porta and Sala~\cite{DPS} have developed a general framework for constructing representations of categorical, $K$-theoretic, and cohomological Hall algebras.
        In particular, they obtain a categorification of the action of the preprojective on the cohomology of Nakajima quiver varieties~\cite[Theorem III.5.9]{DPS}.
        In their setting, the categorical Hall algebra, the KHA, and the CoHA arise from the same correspondence of geometric objects by considering coherent complexes, $G$-theory, and Borel--Moore homology, respectively. This is in contrast to the present paper where we modify the categorical Hall algebra in such a way that its Grothendieck ring recovers the CoHA directly.
        
        \vspace{0.07in}
        
        More recently, Zhou and Zhu~\cite{ZZ} established an integral Künneth formula in equivariant $K$-theory for the derived preprojective stacks $T^*\mcX_d$. They use this formula to factorize the twisted preprojective $K$-theoretic Hall algebras, as an $R(T)$-module, into an ordered tensor product of its slope subalgebras.
        Of particular relevance to the present work is the role of the determinant twist in their monoidal structure. 
        In \cite[Proposition 4.5]{ZZ}, Zhou and Zhu show that their twisted Hall convolution preserves certain subcategories defined by weight conditions, while the ordinary Hall convolution need not preserve these subcategories \cite[Example 4.6]{ZZ}. This is closely related to Proposition~\ref{prop:conv_preserves_poly}.
        Our determinant twist differs from theirs. For example, consider the case where $Q$ is the $A_1$ quiver and $d=e=1$. Informally, let $\mcS$ and $\mcQ$ denote the universal subline and quotient line bundles on the respective Hall correspondences. In this case, our twist is $\mcQ^{-1}$ and the twist of Zhou and Zhu is $(\mcS \otimes \mcQ^{-1}) [1]$.

\subsection{Further Directions}

        Kontsevich and Soibelman have constructed cohomological Hall algebras associated with quivers equipped with a potential $W \in \C[Q]/[\C[Q],\C[Q]]$~\cite{KoSo}.
        Write $W_d = \operatorname{Tr} (W)$ for the corresponding function on $\mcX_d$. Under a suitable grading hypothesis, Pădurariu constructs the categorical Hall algebra associated with $(Q,W)$ by considering graded matrix factorizations $\operatorname{MF}^{\operatorname{gr}} (\mcX_d, W_d)$ and equipping their direct sum with a Hall convolution \cite{Padu1}. One can still make sense of polynomial objects in these categories, so it seems reasonable to expect that these polynomial objects categorify the CoHA for $(Q,W)$. 
    
\vspace{0.07in}

        In light of the discussion in Section~\ref{subsec:connections}, it is natural to ask whether the polynomial Hall category admits a $q$-deformation. One possible approach would be to replace the stacks $\mcX_d$ by their cotangent stacks $T^* \mcX_d$ and work with $\G_m$-equivariant coherent complexes with respect to the scaling action on cotangent fibers. One would then need to find an appropriate analogue of the category of polynomial complexes that is closed under a suitably twisted Hall convolution. 
        It would be interesting to see whether such a construction, together with an analogue of the comparison between equivariant cohomology and equivariant $K$-theory considered in this paper, could be used to categorify the preprojective Hall algebras of Yang and Zhao~\cite{YZ}. 
            
\subsection{Notation and Conventions}
\label{subsec_not_conv}

        We take $\N = \Z_{\geq 0}$. All varieties, algebraic groups, and stacks are defined over $\C$. Unless otherwise specified, $H^*$ denotes Betti cohomology with integer coefficients.
        For an algebraic group $G$ acting on a variety $X$, we write $H_G^* (X) = H^* ([X/G])$.
        
        All categories of sheaves will be triangulated categories of complexes, although the constructions and results can equally well be carried out using their natural dg or stable $\infty$-categorical enhancements. All sheaf functors are understood to be derived. 
        For a triangulated category $\mc{T}$, we write $K_0 (\mc{T})$ for its Grothendieck group.
        For an algebraic stack $\mcX$, we set $K_0 (\mcX) = K_0 (\Perf (\mcX))$. For an algebraic group $G$ acting on a variety $X$, we write $K_0^G (X) = K_0 ([X/G])$.
        
        For a proper map $p$,  we write $p_*$ for the derived pushforward of sheaves, $p_*^H$ for the Gysin map in cohomology, and $p_*^K$ for the induced pushforward in $K$-theory, whenever these maps are defined.
        For the structure map $p : X \to \pt$ of a smooth proper $G$-variety $X$, we denote $p_*^H$ and $p_*^K$ by $\int_X^H$ and $\int_X^K$, respectively.

\subsection*{Acknowledgements}

        The authors are grateful to Sabin Cautis for valuable comments. During their work on the paper, the authors were partially supported by the Simons Collaboration on New Structures in Low-dimensional Topology, grant  SFI-MPS-LDT-00014760-08. 

\subsection*{AI Disclosure}
        In the early stages of this project, ChatGPT found and worked out the details for the proposed CoHA categorification in the motivating example of the $A_2$ quiver.
        The authors subsequently extended this example to general finite quivers without further AI assistance. ChatGPT was also used to assist with literature review.
        
        All text and arguments are entirely human-written, and the authors assume full responsibility for the mathematical correctness and content of the paper.

\section{The \texorpdfstring{$A_1$}{A1} and \texorpdfstring{$A_2$}{A2} Quiver Examples} 

Before proceeding with the general theory, we will briefly outline two important examples: the $A_1$ and $A_2$ quivers.
These examples capture the key modifications to the categorical Hall algebra that need to be made to categorify the cohomological Hall algebra instead.
Namely, they help explain the necessity for working with polynomial complexes and the line bundle appearing in the definition of twisted Hall convolution.

\subsection{The \texorpdfstring{$A_1$}{A1} Quiver}
    
        Let $Q$ be the type $A_1$ quiver with a single vertex and no arrows. For $n \in \N$, we have that $\mcX_n \cong \BGL_n $.
        As triangulated categories, we can identify
        \begin{equation} \label{eq_CQ_A1}
        \mcC_Q \cong \bigoplus_{n \geq 0} D^b \Rep_{\poly} (\GL_n). 
        \end{equation} 
        Let $\mcV$ be the universal line bundle on $\BGL_1$. Under \eqref{eq_CQ_A1}, $E_r = \mcV^{\otimes r}$ corresponds to the $1$-dimensional representation $\C_r$ of $\GL_1$ of weight $r$.
        Moreover, under this identification, twisted Hall convolution is given by determinant-twisted parabolic induction
        \[ 
        V \star W \cong R\Ind_{P_{n,m}}^{\GL_{n+m}} (V \boxtimes (W \otimes \operatorname{det}_{\GL_m}^{-n})),
        \]
        where $P_{n,m}$ is the parabolic subgroup of $\GL_{n+m}$ containing the Borel of upper triangular matrices with Levi subgroup $\GL_n \times \GL_m$. 
        
        Let us now compute $E_r \star E_s$ using this description. Set $G = \GL_2$ and take $B$ to be the Borel of upper triangular matrices. Write $\rho = (1/2, -1/2)$ for the half-sum of positive roots. Let $\C_{(r,s)}$ be the one-dimensional representation of $B$ of weight $(r,s)$. We can then compute
        \[ \C_r \star \C_s \cong R\Ind_B^G (\C_r \boxtimes (\C_s \otimes \operatorname{det}_{\GL_1}^{-1})) \cong R\Ind_B^G (\C_{(r,s-1)}). \]
        The latter can be computed by Borel--Weil--Bott. To do so, set $\gamma = (r,s-1)$. There are three cases to consider.
        \begin{itemize}
            \item \emph{Case 1: $r < s$.} Here $\gamma - \rho = (r-1/2, s-1/2)$ is already strictly antidominant. Borel--Weil--Bott then says that $R\Ind_B^G (\C_{(r,s-1)})$ is isomorphic to the irreducible representation $\bbS_{(s-1, r)} \C^2$ of highest weight $(s-1, r)$.
            \item \emph{Case 2: $r = s$.} Here $\gamma - \rho = (r-1/2, r-1/2)$ is singular. By Borel--Weil--Bott, the derived induction vanishes, i.e., $R\Ind_B^G (\C_{(r,s-1)}) = 0$.
            \item \emph{Case 3: $r > s$.} Here $\gamma - \rho = (r-1/2, s-1/2)$ is strictly dominant. Borel--Weil--Bott then says that $R\Ind_B^G (\C_{(r,s-1)}) \cong \bbS_{(r-1, s)} \C^2 [-1]$.
        \end{itemize}
        In summary,
        \[ \C_r \star \C_s \cong \begin{cases} \bbS_{(s-1, r)} \C^2 & \text{if } r < s, \\ 0 & \text{if } r=s, \\ \bbS_{(r-1, s)} \C^2 [-1] & \text{if } r > s. \end{cases} \]
        Translating back via \eqref{eq_CQ_A1}, we obtain for $0 \leq r < s$,
        \begin{equation}\label{eq:A1_relations}
            E_r \star E_r = 0 \qquad \text{and}\qquad E_s \star E_r \cong (E_r \star E_s) [-1].
        \end{equation}
        
        More generally, for $0 \leq r_1 < \ldots < r_n$, the same argument can be used to show that
        \begin{equation}\label{eq:gen_A1_relations}
            \C_{r_1} \star \ldots \star \C_{r_n} \cong \bbS_\lambda \C^n, \qquad \text{where}\qquad \lambda = (r_n -n+1, r_{n-1} -n +2, \ldots, r_1).
        \end{equation}
        In particular, $\mcC_Q$ is the thick monoidal subcategory of $\bigoplus_n \Perf (\mcX_n)$ generated by $E_r$ for $r \geq 0$.

        \begin{remark}
        If $Q$ is the $A_1$ quiver, then $K_0 (\mcC_Q)$ admits a presentation with generators $a_r = [E_r]$ for $r \geq 0$ subject to the relations
        \[ a_r^2 = 0 \qquad\text{and}\qquad a_r a_s + a_s a_r = 0 \quad (r < s).\]
        In particular, $K_0 (\mcC_Q)$ is an infinite exterior algebra over $\Z$. The underlying triangulated category is the direct sum of derived categories of finite dimensional vector spaces.  
        It might be interesting to compare the $A_1$ example with the subcategory generated by the objects labelled $-2r$, for $r \geq 0$, in Tian's diagrammatic categorification of Clifford algebras~\cite{Tia}.
        \end{remark}
    
\subsection{The \texorpdfstring{$A_2$}{A2} Quiver}

        Let $Q = (1 \to 2)$ be the type $A_2$ quiver.
        The CoHA associated with $Q$ is generated by $u_{1,r}$ and $u_{2,s}$ for $r,s \geq 0$. There is the following quadratic presentation of the CoHA due to Kontsevich--Soibelman \cite[\S 2.8]{KoSo}.
        \begin{equation}
        \label{eq_rel_CoHA_A2}
        \begin{aligned}
            u_{1,r}^2 &= u_{2,r}^2 = 0, & \\
            u_{1,r} u_{1,s} &= -u_{1,s} u_{1,r}, \qquad u_{2,r} u_{2,s} = - u_{2,s} u_{2,r}  &(r < s), \\
            u_{1,r} u_{2,s} &= u_{2,s+1} u_{1,r} - u_{2,s} u_{1,r+1}, 
        \end{aligned}
        \end{equation}
        where $r,s\ge 0$. 
        Theorem~\ref{thm:cat_vertex_and_edge_relations} and Corollary~\ref{cor:presentation} give a categorical lift to this presentation.

        \vspace{0.07in}

        Consider the inclusion of abelian groups $\varphi : \mcH_Q \hookrightarrow \mcH_Q^K$ discussed in Section~\ref{subsec:connections}. 
        We denote the usual shuffle product in the KHA by $\cdot_K$.
        For $i \in \{1,2\}$ and $r \in \Z$, let $z_{i,r} \in K_0 (\mcX_{\epsilon_i})$ be the class of the one-dimensional representation of $\GL_1$ of weight $r$.
        Note that $z_{i,r} = \varphi (u_{i,r})$ for $r \geq 0$. 

        It follows from the $K$-theoretic shuffle product that
        \begin{align*}
            z_{1,r} \cdot_K z_{1,s-1} &= -z_{1,s} \cdot_K z_{1,r-1}, \qquad  z_{2,r} \cdot_K z_{2,s-1} = -z_{2,s} \cdot_K z_{2,r-1} \\
            z_{1,r} \cdot_K z_{2,s+1} &= z_{2,s+1} \cdot_K z_{1,r} - z_{2,s} \cdot_K z_{1,r+1}.
        \end{align*}
        On the image of $\varphi$, write $\varphi (f) \cdot \varphi(g) = \varphi (fg)$ for the transported CoHA product.
        By comparing the two shuffle products on generators, we obtain the following identities.
        \[
        \begin{aligned}
            z_{1,r} \cdot z_{1,s} &= z_{1,r} \cdot_K z_{1,s-1}, & z_{1,r} \cdot z_{2,s} &= z_{1,r} \cdot_K z_{2,s+1}, \\
            z_{2,r} \cdot z_{1,s} &= z_{2,r} \cdot_K z_{1,s}, & z_{2,r} \cdot z_{2,s} &= z_{2,r} \cdot_K z_{2,s-1}.
        \end{aligned}
        \]
        These can be expressed simultaneously by
        \[ z_{i,r} \cdot z_{j,s} = z_{i,r} \cdot_K z_{j,s-\chi_Q (\epsilon_i, \epsilon_j)}, \qquad \chi_Q (d,e) = d_1 e_1 + d_2 e_2 - d_1 e_2. \]
        
        More generally, let $z \in \varphi (H^* (\mcX_d))$ for $d = (d_1, d_2)$ and consider products of the form $z \cdot z_{j,s}$. 
        Associativity requires the shifts to be additive in the dimension vector of the first factor. As a result,
        \[
        \begin{aligned}
            z \cdot z_{1,s} &= z \cdot_K z_{1,s-d_1}, & z \cdot z_{2,s} &= z \cdot_K z_{2,s+d_1 -d_2}.
        \end{aligned}
        \]  
        Equivalently,
        \[ z \cdot z_{j,s} = z \cdot_K z_{j, s-\chi_Q (d,\epsilon_j)}. \]

        Now let $w \in \varphi (H^* (\mcX_e))$ for some dimension vector $e$ and consider products of the form $z \cdot w$.
        We can write $w$ as a $\Z$-linear combination of products of $z_{i,r}$'s.
        The preceding calculations suggest that we should simultaneously shift all $e_j$ indices in the product corresponding to the vertex $j$ by $-\chi_Q (d,\epsilon_j)$.

        \vspace{0.07in}

        In the categorification, we upgrade these shifts to twists by determinant line bundles. We will conclude the section with an explicit example of this for the dimension vectors $d= \epsilon_1$ and $e = \epsilon_2$. Since $\chi_Q (\epsilon_1, \epsilon_2) = -1$, we have that $z_{1,r} \cdot z_{2,s} = z_{1,r} \cdot_K z_{2,s+1}$. The Hall correspondence takes the form
        \[ \mcX_{\epsilon_1} \times \mcX_{\epsilon_2} = \BGL_1 \times \BGL_1 \stackrel{q}{\longleftarrow} [\{0\}/\GL_1^{\times 2}] \stackrel{p}{\longrightarrow} [\A^1 / \GL_1^{\times 2}] = \mcX_{\epsilon_1 + \epsilon_2}. \]
        Let $\mcV_2$ be the tautological line bundle on $\mcX_{\epsilon_2}$ and recall that $z_{2,s} = [\mcV_2^{\otimes s}]$. As a result, $E_{2,s+1} = E_{2,s} \otimes \det \mcV_2$.
        This suggests defining
        \[ E_{1,r} \star E_{2,s} = E_{1,r} \star_K (E_{2,s} \otimes \det \mcV_2) := p_* q^* (E_{1,r} \boxtimes (E_{2,s} \otimes \det \mcV_2)) \cong p_* (q^* (E_{1,r} \boxtimes E_{2,s}) \otimes \mcL_{\epsilon_1, \epsilon_2}), \]
        where $\mcL_{\epsilon_1, \epsilon_2} = q^* (\mcO_{\BGL_1} \boxtimes \det \mcV_2)$. 
        
        In the opposite order, we have that $\chi_Q (\epsilon_2, \epsilon_1) = 0$, so no twist is needed.
        In other words,
        \[ E_{2,r} \star E_{1,s} = E_{2,r} \star_K E_{1,s}.  \]

        \vspace{0.07in}

        In both the $A_1$ and $A_2$ examples, we see that the desired multiplication is obtained by twisting the second factor by the $-\chi_Q (\epsilon_i,\epsilon_j)$th power of the tautological bundle on the second factor. In Section~\ref{subsec:convolution}, motivated by our calculations in the KHA, we generalize this observation to arbitrary quivers and dimension vectors.
    
\section{Proof of the Main Results}

\subsection{Polynomial Perfect Complexes}
    
        \begin{definition}
            Let $\mc{X}$ be an algebraic stack. A \emph{polynomial datum} for $\mc{X}$ is a collection of maps $\Delta = (q_i : \mc{X} \to \BGL_{r_i})_{i \in I}$ with $I$ finite.
        \end{definition}
    
        Since $\BGL_r$ classifies rank-$r$ vector bundles, a polynomial datum $\Delta = (q_i)_{i \in I}$ is the same as a finite collection of vector bundles on $\mc{X}$. Consider first a single map $q : \mc{X} \to \BGL_r$.
        The pullback along $q$ defines a functor
        \[ q^* : \Perf (\BGL_r) \to \Perf (\mcX) \]
        which takes the tautological bundle to the associated vector bundle of rank $r$ on $\mc{X}$.
        It is convenient to identify $\Perf (\BGL_r)$ with $D^b \Rep_{\fd} (\GL_r)$. Under this identification, $D^b \Rep_{\poly} (\GL_r)$ is a full subcategory of $\Perf (\BGL_r)$. As a consequence, we have a functor
        \[ q^* : D^b \Rep_{\poly} (\GL_r) \to \Perf (\mcX). \]
        
        \begin{definition}
            Let $\mc{X}$ be an algebraic stack with polynomial datum $\Delta$. Define the category of \emph{$\Delta$-polynomial complexes} on $\mc{X}$ to be the thick subcategory
            \[ \Perf_{\poly}^{\Delta} (\mcX) = \thick_{\Perf (\mc{X})} \left\{ \bigotimes_{i \in I} q_i^* W_i : W_i \in D^b \Rep_{\poly} (\GL_{r_i})  \right\}. \]
            When the choice of polynomial datum is clear from context, we will omit the $\Delta$ superscript.
        \end{definition}
        Note that both the category of perfect complexes and its polynomial subcategory are idempotent-complete. 
    
        \begin{example}
            \begin{enumerate}
                \item For $\mcX = \BGL_n$, take $\Delta = (\id_{\mcX})$. Then $\Perf_{\poly} (\BGL_n)$ is equivalent to $D^b \Rep_{\poly} (\GL_n)$.
                \item Let $\mcX = [\Gr (r,n)/\GL_n]$. The universal subbundle $\mcS$ and quotient bundle $\mcQ$ define a polynomial datum. Then $\Perf_{\poly} (\mcX)$ is generated as a thick subcategory by the complexes
                \[ \bbS_{\lambda} \mcS \otimes \bbS_{\mu} \mcQ, \]
                where $\ell (\lambda) \leq r$ and $\ell (\mu) \leq n-r$.
                \item For a quiver $Q$ and dimension vector $d$, the maps $\mcX_d \to \BGL_{d_i}$ given by $V \mapsto V_i$ define a polynomial datum.
                Then $\Perf_{\poly} (\mcX_d) = \mcC_d$.
                \item One can always equip $\mcX$ with a trivial polynomial datum via the map $\mcX \to \BGL_0 = \pt$ or by taking an empty family. In this case, $\Perf_{\poly} (\mcX)$ is generated by $\mcO_{\mcX}$.
            \end{enumerate}
        \end{example}
    
        Polynomial perfect complexes have the following functorial properties with respect to tensor products, pullbacks, and external products.
        \begin{enumerate}
            \item $\Perf_{\poly} (\mcX)$ is closed under tensor products.
            \item If $f : \mc{Y} \to \mc{X}$ is a morphism of stacks, then the pullback restricts to a functor $f^* : \Perf_{\poly}^{\Delta} (\mcX) \to \Perf_{\poly}^{f^* \Delta} (\mc{Y})$, where $f^* \Delta = (q_i \circ f)_{i \in I}$.
            \item If $\mc{X}$ and $\mc{Y}$ are stacks with polynomial data, then one can form a polynomial datum for $\mc{X} \times \mc{Y}$ via the projections $\mc{X} \times \mc{Y} \to \mc{X}$ and $\mc{X} \times \mc{Y} \to \mc{Y}$. For this datum, the external product $\boxtimes$ preserves polynomial perfect complexes.
        \end{enumerate}
    
        \subsection{Twisted Hall Convolution}\label{subsec:convolution}
        
        Let $d,e \in \N^{Q_0}$. Consider the moduli stack $\mcX_{d,e}$ of short exact sequences $0 \to S \to V \to T \to 0$ of quiver representations with $\dim S = d$ and $\dim T = e$.
        The Hall correspondence is
\begin{equation}\label{eq_corr}\begin{tikzcd}[row sep=0.1cm]
        \mcX_d \times \mcX_e & {\mcX_{d,e}} \arrow[l, "q"'] \arrow[r, "p"]         & \mcX_{d+e}, \\
        {(S, V/S)}           & (S \subset V) \arrow[l, maps to] \arrow[r, maps to] & V.         
        \end{tikzcd}\end{equation}
        Note that $p$ is representable and proper, and $q$ is smooth (see \cite[\S 2.2]{KoSo} and \cite[Theorem 3.3]{Padu1}). Pull-push along the Hall correspondence would make $\bigoplus_d \Perf (\mcX_d)$ into the categorical Hall algebra defined by Pădurariu, which categorifies the $K$-theoretic Hall algebra~\cite{Padu1}. To categorify the shuffle product, we twist by a line bundle on $\mcX_{d,e}$.
    
        Recall that $a_{ij}$ is the number of arrows $i \to j$ in $Q$. Define 
        \[ A_Q (d,e) = \sum_{i,j} a_{ij} d_i e_j \qquad\text{and}\qquad \chi_Q (d,e) = d \cdot e - A_Q (d,e).\]
    
        For each vertex $i \in Q_0$, there are universal bundles $\mcS_i$ and $\mcQ_i$ on $\mcX_{d,e}$ whose fibers at a point $(S \subset V) \in \mc{X}_{d,e}$ are $S_i$ and $(V/S)_i$, respectively. We then define a line bundle on $\mcX_{d,e}$ by
        \[ \mcL_{d,e} = \bigotimes_{j \in Q_0} (\det \mcQ_j)^{-\chi_Q (d, \epsilon_j)} .\]
        Define the twisted Hall convolution by
        \begin{equation}\label{eq:tw_conv}
            \star : \Perf (\mcX_d) \times \Perf (\mcX_e) \to \Perf (\mcX_{d+e}), \qquad \mcF \star \mcG = p_* ( q^* (\mcF \boxtimes \mcG) \otimes \mcL_{d,e}).
        \end{equation}
        Twisted Hall convolution is well-defined since pullback preserves perfect complexes, and $p$ is proper and representable with smooth target. Indeed, $p_*$ preserves bounded coherent complexes and every bounded coherent complex on $\mcX_{d+e}$ is perfect.
    
        \begin{lem}\label{lem:tw_conv_is_assoc}
            Twisted Hall convolution $\star$ makes $\bigoplus_d \Perf (\mcX_d)$ into a monoidal category.
        \end{lem}
        \begin{proof}
            Let $\mcX_{d,e,f}$ be the moduli stack of flags of quiver representations $V_1 \subseteq V_2 \subseteq V_3$ such that $\dim V_1 = d$, $\dim (V_2/V_1) = e$, and $\dim (V_3/V_2) = f$.
            Consider the following variant of the Hall correspondence
            \[ \mcX_d \times \mcX_e \times \mcX_f \stackrel{q_3}{\leftarrow} \mcX_{d,e,f} \stackrel{p_3}{\to} \mcX_{d + e + f}, \]
            where $q_3 (V_1 \subseteq V_2 \subseteq V_3) = (V_1, V_2/V_1, V_3/V_2)$ and $p_3 (V_1 \subseteq V_2 \subseteq V_3) = V_3$. 
            For any $1 \leq a < b \leq 3$ and $i \in Q_0$, we can form a vector bundle $\mc{Y}_i (a,b)$ on $\mcX_{d,e,f}$ whose fiber at $(V_1 \subseteq V_2 \subseteq V_3)$ is $(V_b)_i/ (V_a)_i$. For $g \in \N^{Q_0}$, define the line bundle
            \[ \mcL_g (a,b) = \bigotimes_j (\det \mc{Y}_j (a,b))^{-\chi_Q (g, \epsilon_j)}. \]
    
            Flat base change and the projection formula give
            \begin{align*}(\mc{F} \star \mc{G}) \star \mc{H} & \cong p_{3*} \left( q_3^* (\mc{F} \boxtimes \mc{G} \boxtimes \mc{H}) \otimes \mcL_d (1,2) \otimes \mcL_{d+e} (2,3) \right), \\
             \mc{F} \star (\mc{G} \star \mc{H}) & \cong p_{3*} \left( q_3^* (\mc{F} \boxtimes \mc{G} \boxtimes \mc{H}) \otimes \mcL_e (2,3) \otimes \mcL_d (1,3) \right). 
             \end{align*}
            It then suffices to show that there is an isomorphism
            \begin{equation}\label{eq:tw_conv_is_assoc}
                \mcL_d (1,2) \otimes \mcL_{d+e} (2,3) \cong \mcL_e (2,3) \otimes \mcL_d (1,3) .
            \end{equation}
            The universal flag on $\mcX_{d,e,f}$ gives a short exact sequence
            \[ 0 \to V_2/V_1 \to V_3/V_1 \to V_3/V_2 \to 0.\]
            As a result, taking determinants at each vertex gives a canonical isomorphism
            \[ \mcL_d (1,3) \cong \mcL_d (1,2) \otimes \mcL_d (2,3). \]
            Moreover, $\chi_Q (d+e, \epsilon_j) = \chi_Q (d, \epsilon_j) + \chi_Q (e, \epsilon_j)$, so there is a canonical isomorphism
            \[ \mcL_{d+e} (2,3) \cong \mcL_d (2,3) \otimes \mcL_e (2,3).  \]
            We then conclude that both sides of \eqref{eq:tw_conv_is_assoc} are canonically isomorphic to $\mcL_d (1,2) \otimes \mcL_d (2,3) \otimes \mcL_e (2,3)$.
    
            We claim that $\mcO_{\mcX_0}$ is a unit for the twisted Hall convolution. 
            We start by showing the left unit isomorphism $\mcO_{\mcX_0} \star \mcF \cong \mcF$.
            A representation $V$ of $Q$ has a unique subrepresentation of dimension zero, so $\mcX_{0,d} \cong \mcX_d$. Under this identification, $p$ and $q$ are identity maps. On the other hand, $\mcL_{0,d} \cong \mcO_{\mcX_d}$ since $-\chi_Q (0, \epsilon_i) = 0$ for all $i$. The left unit isomorphism immediately follows.
    
            We next prove the right unit isomorphism $\mcF \star \mcO_{\mcX_0} \cong \mcF$. A representation $V$ of $Q$ has a unique quotient of dimension zero, so $\mcX_{d,0} \cong \mcX_d$. Again, both $p$ and $q$ become identity maps under the natural identifications. Finally, every quotient bundle $\mcQ_j = 0$, so $\mcL_{d,0} = \mcO_{\mcX_d}$. The right unit isomorphism follows.
    
            It is routine to check that the pentagon and triangle identities are satisfied, and hence $\bigoplus_d \Perf (\mcX_d)$ is monoidal.
        \end{proof}
    
        \vspace{0.08in}
    
        Set $V_i = \C^{d_i + e_i}$, $G = G_{d+e}$, $R = R_{d+e}$ as in \eqref{eq_V_G_R}, and $F = \prod_i \Gr (d_i, V_i)$.
        Let $Z$ be the incidence variety of pairs $(A_{\bullet}, U_{\bullet}) \in R \times F$ with $A_h (U_i) \subseteq U_j$ for every arrow $h : i \to j$. Note that $\mcX_{d,e} = [Z/G]$, and $p$ factors as the $G$-equivariant composite 
        \begin{equation}\label{eq_k} Z \stackrel{k}{\hookrightarrow} R \times F \stackrel{\pr_R}{\to} R, 
        \end{equation}
        where $\pr_R$ and $\pr_F$ denote the projections from $R \times F$ to the two factors. 
    
        Write $\mcS_i^F$ and $\mcQ_i^F$ for the pullbacks to $F$ of the universal subbundle and quotient bundle on $\Gr (d_i, V_i)$. Define a vector bundle on $F$ by
        \[ N = \bigoplus_{h : i \to j} \mc{H}om (\mcS_i^F, \mcQ_j^F).\]
        We can define a section $\sigma$ of the $R \times F$-bundle $\pr_F^* N$ as follows. First, observe that at a point $(A_{\bullet}, U_{\bullet}) \in R \times F$, the fiber of $\pr_F^* N$ is $\bigoplus_{h : i \to j} \Hom (U_i, V_j / U_j)$. For each $h : i \to j$, the $h$-component of $\sigma (A_{\bullet}, U_{\bullet})$ is defined to be the composition
        \begin{equation}\label{eq:pushforward_in_Z}
         U_i \hookrightarrow V_i \stackrel{A_h}{\to} V_j \twoheadrightarrow V_j / U_j. 
        \end{equation}
        The composite vanishes precisely when $A_h (U_i) \subseteq U_j$, so $\sigma^{-1} (0) = Z$. For each arrow $h : i \to j$, the tautological inclusion and quotient maps induce a surjective morphism of vector bundles on $F$
        \[ \mc{H}om (V_i \otimes \mcO_F, V_j \otimes \mcO_F) \twoheadrightarrow \mc{H}om (\mcS_i^F, \mcQ_j^F). \]
        Taking the direct sum over all arrows yields a canonical $G$-equivariant surjection of vector bundles 
        \[ \rho : R \otimes \mcO_F \twoheadrightarrow N. \]
        Observe that $R \times F$ is the total space of the $R$-trivial bundle $R \otimes \mcO_F$ over $F$. Consequently, $\rho$ induces a section $\sigma \in \Gamma (R \times F, \pr_F^* N)$, which is precisely the section \eqref{eq:pushforward_in_Z}. Moreover, $Z$ is the total space of $\ker \rho$. We conclude that $\sigma$ is transverse, $Z$ is smooth, and the codimension of $Z$ in $R \times F$ is $\rank (N)$. 

        \begin{lem}\label{lem:pushforward_in_Z}
        Let $k : Z \hookrightarrow R \times F$ denote the inclusion map.
        \begin{enumerate}
            \item $k_*^H 1_Z = \pr_F^* c_{\operatorname{top}} (N) \in H_G^* (R \times F)$;
            \item $k_*^K [\mc{O}_Z] = \pr_F^* \lambda_{-1} (N^{\vee}) \in K_0^G (R \times F)$.
        \end{enumerate}
        \end{lem}
        \begin{proof}
            Let $0_{\pr_F^* N}$ be the $0$-section of the bundle $\pr_F^* N$ over $R \times F$. 
            Since $\sigma$ is transverse, 
            \[ k_*^H 1_Z = \sigma^* \left( (0_{\pr_F^* N})_*^H 1_{R \times F} \right)  = 0_{\pr_F^* N}^* \left( (0_{\pr_F^* N})_*^H 1_{R \times F} \right) = c_{\operatorname{top}} (\pr_F^* N). \]
            Here the first equality follows from transverse base change, the second from the $G$-equivariant homotopy between $\sigma$ and the zero section $0_{\pr_F^* N}$, and the third from the self-intersection formula. 
            
            Let $r = \rank (N)$. For the $K$-theoretic analogue, consider the $G$-equivariant Koszul resolution of $k_* \mcO_Z$ associated with $\sigma$,
            \begin{equation}\label{eq:koszul_resolution}
            \begin{tikzcd}[column sep=small]
            0 \arrow[r] & \bigwedge^r (\pr_F^* N)^{\vee} \arrow[r] & \cdots \arrow[r] & \bigwedge^2 (\pr_F^* N)^{\vee} \arrow[r] & (\pr_F^* N)^{\vee} \arrow[rrr, "\varphi \mapsto \varphi (\sigma)"] & & & \mcO_{R \times F} \arrow[r] & k_* \mcO_Z \arrow[r] & 0
            \end{tikzcd}
            \end{equation}
            Since $\sigma$ is transverse, this sequence is exact. As a result, after passing to $K_0^G (R \times F)$, we have
            \[ k_*^K [\mcO_Z] = \sum_{m=0}^r (-1)^m \left[ \bigwedge^m (\pr_F^* N)^{\vee} \right] = \pr_F^* \lambda_{-1} (N^{\vee}).\]
        \end{proof}
    
        Both statements in Lemma~\ref{lem:pushforward_in_Z} are instances of the same geometric principle: the class of the transverse zero locus of a section is the Euler class of the corresponding vector bundle. The discrepancy in the two formulas reflects the different Euler classes in $K$-theory and Betti cohomology. We include the proof because we use the Koszul resolution again in \eqref{eq:gen_koszul_resolution_1}.
    
        \vspace{0.08cm}
    
        We can give $\mcX_{d,e}$ a polynomial datum via the maps 
        \[ \BGL_{d_i} \leftarrow \mcX_{d,e} \to \BGL_{e_i}, \qquad S_i \mapsfrom (S \subset V) \mapsto (V/S)_i. \]
        Then $\Perf_{\poly} (\mcX_{d,e})$ is generated by the vector bundles
        \[ \mcE_{\lambda, \mu} = q^* (\mcE_{\lambda} \boxtimes \mcE_{\mu}), \]
        where $q$ is defined in \eqref{eq_corr}.
    
        \begin{lem}\label{lem:poly_rep_detection}
            Consider the standard representations $U$ and $W$ of $\GL_n$ and $\GL_m$, respectively. For all $0 \leq k \leq nm$,
            \[ V = (\det W)^n \otimes \bigwedge^k (U \otimes W^{\vee}) \]
            is a polynomial representation of $\GL_n \times \GL_m$.
        \end{lem}
        \begin{proof}
            As a $\GL_n$-representation, $V$ is polynomial since $V \cong \bigwedge^k (U^{\oplus m})$.
            To treat the structure as a $\GL_m$-representation, set $E = U \otimes W^{\vee}$. The exterior product gives a $\GL (E)$-equivariant perfect pairing that induces a canonical isomorphism 
            \[ \bigwedge^k E \cong \left( \bigwedge^{nm-k} E \right)^{\vee} \otimes \det (E).  \]
            After pullback along the natural homomorphism $\GL_n \times \GL_m \to \GL (E)$, there is an isomorphism
            \[ V \cong (\det U)^m \otimes \bigwedge^{nm-k} (U^{\vee} \otimes W). \]
            Therefore, as a $\GL_m$-representation, $V \cong \bigwedge^{nm-k} (W^{\oplus n})$. 
            Since $V$ is polynomial as both a $\GL_n$- and a $\GL_m$-representation, it is polynomial as a $\GL_n \times \GL_m$-representation.
        \end{proof}
    
        \begin{lem}\label{lem:cohom_of_grass_is_polynomial}
            Let $G = \GL (V)$, with $\dim V = n= a+b$. Equip $[\Gr (a,V)/G]$ with the polynomial datum $(\mcS, \mcQ)$ consisting of the universal subbundle and quotient bundle.
            For all $\mcF \in \Perf_{\poly} ([\Gr(a,V)/G])$,
            \[ R\Gamma (\Gr (a,V), \mcF \otimes (\det \mcQ)^{-a}) \in D^b \Rep_{\poly} (G).\]
        \end{lem}
        \begin{proof}
            Since $D^b \Rep_{\poly} (G)$ is a thick subcategory of $D^b \Rep_{\fd} (G)$, and the functor $R\Gamma (\Gr (a,V), - \otimes (\det \mcQ)^{-a})$ is triangulated, it suffices to consider $\mcF = \bbS_{\alpha} \mcS \otimes \bbS_{\beta} \mcQ$, where $\alpha, \beta$ are partitions padded with zeros to lengths $a$ and $b$, respectively. 
            If $a=0$ or $b=0$, then the Grassmannian is a point and $(\det \mcQ)^{-a}$ is trivial. As a result, we may assume that $a,b > 0$ and write $\mcG = \mcF \otimes (\det \mcQ)^{-a}$.
    
            Regard $\Gr (a, V)$ as the Grassmannian of rank-$b$ quotients of $V$. We view $\alpha$ and $\beta$ as dominant weights for $\GL_a$ and $\GL_b$, respectively.
            Define the sequences $\gamma = (\beta_1 - a, \ldots, \beta_{b} - a, \alpha_1, \ldots, \alpha_a)$ and $\delta = (n-1, n-2, \ldots, 0)$.
            Write $\operatorname{sort} (\gamma + \delta)$ for the sequence obtained by rearranging the entries of 
            \begin{equation}\label{eq:cohom_of_grass_is_polynomial}
                \gamma + \delta = (\beta_1 + b -1, \ldots, \beta_b, \alpha_1 + a - 1, \ldots, \alpha_a)
            \end{equation}
            in nonincreasing order, and define $\widetilde{\gamma} = \operatorname{sort} (\gamma + \delta) - \delta$.
            By Bott's theorem for Grassmannians (see \cite[Theorem 2.2]{RWW} or \cite[Corollary 4.1.9]{Wey}), $H^k (\Gr (a,V), \mcG)$ either vanishes or is an irreducible $G$-representation of highest weight $\widetilde{\gamma}$. From \eqref{eq:cohom_of_grass_is_polynomial}, we see that the smallest entry of $\gamma + \delta$ is either $\alpha_a$ or $\beta_b$. In either case, $\widetilde{\gamma}_n \geq 0$, and so the resulting $G$-representation is polynomial.
        \end{proof}
    \begin{prop}\label{prop:conv_preserves_poly}
            If $\mcF \in \mcC_d$ and $\mcG \in \mcC_e$, then $\mcF \star \mcG \in \mcC_{d+e}$. As a result, $\mcC_Q$ is a monoidal category.
        \end{prop}
        \begin{proof}
            Since the Schur bundles generate $\mcC_d$ and $\mcC_e$ as thick subcategories and $\star$ is exact in each variable, it suffices to prove that
            \[ p_* (\mcE_{\lambda, \mu} \otimes \mcL_{d,e}) \in \mcC_{d+e}. \]
    
            Set $s = \pr_F \circ k:Z\lra F$. Recall the bundles $\mcS_i^F$ and $\mcQ_i^F$ corresponding to the tautological subbundle and quotient bundle on $\Gr (d_i, d_i + e_i)$. 
            Define a vector bundle on $F$ by
            \[ \mcE_{\lambda, \mu}^F = \bigotimes_{i \in Q_0} \left( \bbS_{\lambda^{(i)}} \mcS_i^F \otimes \bbS_{\mu^{(i)}} \mcQ_i^F \right). \]
            It is clear that $\mcE_{\lambda, \mu} \cong s^* \mcE_{\lambda, \mu}^F$. Likewise, define line bundles $\mcL_0^F = \bigotimes_i (\det \mcQ_i^F)^{-d_i}$ and $\mcL_1^F = \bigotimes_{h : i \to j} (\det \mcQ_j^F)^{d_i}$. Then $\mcL_{d,e} \cong s^* (\mcL_0^F \otimes \mcL_1^F)$.
            The projection formula gives an isomorphism
            \[ p_* (\mcE_{\lambda, \mu} \otimes \mcL_{d,e}) \cong \pr_{R*} \left( \pr_F^* (\mcE_{\lambda, \mu}^F \otimes \mcL_0^F \otimes \mcL_1^F) \otimes k_* \mcO_Z \right). \]
            
            Consider the $G$-equivariant Koszul resolution of $k_* \mcO_Z$ in \eqref{eq:koszul_resolution}. It suffices to show that
            \begin{equation}\label{eq:conv_preserves_poly_2}
                \pr_{R*} \pr_F^* (\mcF_m \otimes \mcL_0^F) \in \mcC_{d+e}, \qquad \text{where}\qquad \mcF_m = \mcE_{\lambda, \mu}^F \otimes \mcL_1^F \otimes \bigwedge^m N^{\vee},
            \end{equation}
            for $0 \leq m \leq \rank (N)$. We claim that $\mcF_m$ is a polynomial perfect complex on $[F/G]$. Since $\mcE_{\lambda, \mu}^F$ is polynomial by construction, the only content of the claim is that $\mcL_1^F \otimes \bigwedge^m N^{\vee}$ is polynomial as well. The latter decomposes as a direct sum of tensor products of vector bundles of the form
            \[ (\det \mcQ_j^F)^{d_i} \otimes \bigwedge^k \left( \mcS_i^F \otimes (\mcQ_j^F)^{\vee} \right) \]
            for arrows $i \to j$. By Lemma~\ref{lem:poly_rep_detection}, each such factor is obtained by pulling back a polynomial representation along the morphism $[F/G] \to \BGL_{d_i} \times \BGL_{e_j}$ classifying $\mcS_i^F$ and $\mcQ_j^F$. Therefore, $\mcF_m$ is polynomial. 
            Finally, to show \eqref{eq:conv_preserves_poly_2}, we use flat base change to produce a natural isomorphism
            \[ \pr_{R*} \pr_F^* (\mcF_m \otimes \mcL_0^F) \cong \pi_{d+e}^* R\Gamma (F, \mcF_m \otimes \mcL_0^F), \]
            where $\pi_{d+e} : \mcX_{d+e} \to BG_{d+e}$ is the map that forgets the arrow maps
            The preceding argument shows that $\mcF_m$ is obtained by pulling back a polynomial representation of $\prod_i (\GL_{d_i} \times \GL_{e_i})$.
            By semisimplicity, $\mcF_m$ is a direct sum of tensor products over $i$ of bundles of the form $\bbS_{\alpha} \mcS_i^F \otimes \bbS_{\beta} \mcQ_i^F$.
            We can then apply the Künneth formula and Lemma~\ref{lem:cohom_of_grass_is_polynomial} to deduce that $R\Gamma (F, \mcF_m \otimes \mcL_0^F)$ is polynomial. Finally, by semisimplicity again, the pullback of this complex along $\pi_{d+e}$ is a finite direct sum of shifts of Schur bundles.
        \end{proof}
    
        \begin{remark}\label{rem:summands_are_not_needed}
            The proof of Proposition~\ref{prop:conv_preserves_poly} establishes something slightly stronger. Namely, the convolution of two Schur bundles is obtained by taking finitely many shifts, direct sums, and cones of Schur bundles. As a result, if we define $S_d$ as the $\Z$-span of the Schur classes $[\mcE_{\lambda}]$ in $K_0 (\mcC_d)$, then $S_d \star S_e \subseteq S_{d+e}$.
        \end{remark}
    
\subsection{The Positive Heisenberg Grading}\label{subsec:heisenberg}

        Fix $d \in \N^{Q_0}$. For each $N \in \N$, consider the thick subcategory of $\Perf (\mcX_d)$ generated by the Schur bundles $\mcE_{\lambda}$ with $\ell (\lambda^{(i)} ) \leq d_i$ and $\abs{\lambda} = \sum_i \abs{\lambda^{(i)}} = N$,
        \[ \mcC_{d, N} = \thick_{\Perf (\mcX_d)} \{ \mcE_{\lambda} : \ell (\lambda^{(i)} ) \leq d_i, \abs{\lambda} = N \}. \]
        We also set $\mcC_{d,N} = 0$ for $N < 0$.
        Clearly, $\mcC_d$ is thickly generated by the subcategories $\mcC_{d,N}$ for $N \in \Z$.

        Let $d,e \in \N^{Q_0}$, and write $A_Q (d,e) = \sum_{h : i \to j} d_i e_j$.
        Define the  \emph{positive Heisenberg monoid} by 
        \[ H_Q^+ := \left\{ u^d c^N  : d \in \N^{Q_0}, N \in \N \right\},\]
        where multiplication is given by
        \[ c^N c^M = c^{N+M}, \qquad c^N u^d = u^d c^N, \qquad u^d u^e = u^{d+e} c^{A_Q (d,e)}. \]
        The monoid is commutative if and only if $Q$ is symmetric. 
        Define
        \begin{equation}\label{eq_B_D} \mcC_{u^d c^N} = \mcC_{d, N-b(d)}, \qquad\text{where}\qquad b(d) = \sum_{i \in Q_0} \binom{d_i}{2}. 
        \end{equation}

        We claim that the family $(\mcC_g)_{g \in H_Q^+}$ makes $\mcC_Q$ into an $H_Q^+$-graded monoidal category. 
        To prove this, we reinterpret the graded pieces in terms of $\G_m$-actions on perfect complexes.
        We recall some standard facts about weight decompositions in equivariant derived categories. We omit most of the proofs and defer to \cite[\S 5]{BS} and \cite[\S 5.1.1]{Padu1} for details.

        Let $G$ be a reductive algebraic group acting on a smooth quasi-projective variety $Y$. Suppose that we are given a central one-parameter subgroup 
        \[ \delta : \G_m \hookrightarrow G \]
        acting trivially on $Y$. Write $\mc{Y} = [Y/G]$. The restriction of the $G$-equivariant structure on a coherent sheaf $\mcF$ on $Y$ along $\delta$ determines a weight space decomposition
        \[ \mcF = \bigoplus_{N \in \Z} \mcF^{(N)} \]
        into $G$-equivariant coherent subsheaves, where $\delta (t)$ acts on $\mcF^{(N)}$ by multiplication by $t^N$.

        \begin{definition}
            We say that $\mcF \in \Perf (\mc{Y})$ has \emph{pure scalar weight} $N$ if each of its cohomology sheaves has weight $N$.
            We denote the full subcategory of perfect complexes of pure scalar weight $N$ by $\Perf (\mc{Y})^{(N)}$.
        \end{definition}

        The weight space decomposition of $G$-equivariant coherent sheaves induces an orthogonal decomposition of triangulated categories
        \[
            \Perf (\mc{Y}) = \bigoplus_{N \in \Z} \Perf (\mc{Y})^{(N)}.
        \]
        Moreover, the projection functors
        \[ \pr_N : \Perf (\mc{Y}) \to \Perf (\mc{Y})^{(N)} \]
        are $t$-exact with respect to the standard $t$-structure, and hence commute with cohomology. 
        Since every coherent sheaf has only finitely many nonzero weight components and every perfect complex has bounded coherent cohomology, any given perfect complex has only finitely many weights.

        We recall the following standard compatibilities between weight space decompositions and sheaf functors (see \cite[Theorem 5.4 and Proposition 5.6]{BS}).
        
        \begin{lem}\label{lem:weights_and_sheaf_functors}
            Let $Y$ and $Y'$ be smooth quasi-projective $G$-varieties on which $\delta$ acts trivially. Write $\mc{Y} = [Y/G]$.
            \begin{enumerate}
                \item If $\mcF \in \Perf (\mc{Y})^{(N)}$ and $\mcG \in \Perf (\mc{Y})^{(M)}$, then
                \[ \mcF \otimes \mcG \in \Perf (\mc{Y})^{(N+M)} \qquad\text{and}\qquad \mathcal{H}om (\mcF, \mcG) \in \Perf (\mc{Y})^{(M-N)}. \]
                \item If $f : Y \to Y'$ is a $G$-equivariant morphism, then $f^*$ preserves weights. If $f$ is proper, then $f_*$ also preserves weights.
            \end{enumerate}
        \end{lem}

        We can now specialize to our setting.
        Let $\delta_d : \G_m \to G_d$ be the cocharacter given by the scaling action on each $V_i$, i.e., $t \mapsto (t \cdot \id_{V_i})_{i \in Q_0}$. Since $\delta_d$ acts trivially on $R_d$, we obtain an orthogonal decomposition
        \begin{equation}\label{eq:weight_space_decomp} 
            \Perf (\mcX_d) = \bigoplus_{N \in \Z} \Perf (\mcX_d)^{(N)}. 
        \end{equation}
        For $d = 0$, our convention is that every object has scalar weight zero.

        \begin{lem}\label{lem:N_weight_spaces}
            For $N \in \Z$, we have
            \[ \mcC_{d,N} = \mcC_d \cap \Perf (\mcX_d)^{(N)}. \]
        \end{lem}
        \begin{proof}
            Each tautological vector bundle $\mcV_i$ has pure scalar weight $1$. Since each Schur functor $\bbS_{\lambda^{(i)}}$ is homogeneous of degree $\abs{\lambda^{(i)}}$, it follows that $\mcE_{\lambda}$ has pure scalar weight $\abs{\lambda}$. As a result, $\mcC_{d,N} \subseteq \Perf (\mcX_d)^{(N)}$. On the other hand, $\pr_N (\mcE_{\lambda})$ is isomorphic to $\mcE_{\lambda}$ when $\abs{\lambda} = N$ and otherwise is zero. Since $\pr_N$ is exact and preserves direct summands, it follows that $\pr_N (\mcC_d) \subseteq \mcC_{d,N}$.
            Every object of $\mcC_d$ of pure scalar weight $N$ is fixed by $\pr_N$, which proves the reverse inclusion.
        \end{proof}

        \begin{theorem}\label{thm:Heisenberg_grading}
            Let $Q$ be a finite quiver. The polynomial Hall category $\mcC_Q$ is $H_Q^+$-graded. More precisely,
            \begin{enumerate}
                \item There is an orthogonal decomposition of triangulated categories
                \[ \mcC_Q = \bigoplus_{g \in H_Q^+} \mcC_g.\]
                \item The monoidal unit $\mcO_{\mcX_0}$ belongs to $\mcC_1$, and for all $g, h \in H_Q^+$, 
                \[ \mcC_{g} \star \mcC_{h} \subseteq \mcC_{gh}, \]
                where the multiplication takes place in $H_Q^+$.
            \end{enumerate}
        \end{theorem}
        \begin{proof}
            The direct sum decomposition follows immediately from Lemma~\ref{lem:N_weight_spaces} and the weight space decomposition \eqref{eq:weight_space_decomp}.
            Each nonzero $\mcC_{d,N}$ occurs in degree $g = u^d c^{N + b(d)}$; however, note that some Heisenberg degrees index the zero category.

            The monoidal unit $\mcO_{\mcX_0}$ has scalar weight zero, so it belongs to $\mcC_1$. 
            To establish compatibility with convolution, we first claim that
            \begin{equation}\label{eq:Heisenberg_grading_1}
                \mcC_{d,N} \star \mcC_{e,M} \subseteq \mcC_{d+e, N+M-\chi_Q (d,e)}.
            \end{equation}
            Let $\mcF \in \mcC_{d,N}$ and $\mcG \in \mcC_{e,M}$. By Proposition~\ref{prop:conv_preserves_poly}, $\mcF \star \mcG \in \mcC_{d+e}$. In light of Lemma~\ref{lem:N_weight_spaces}, it then suffices to determine the scalar weight of $\mcF \star \mcG$. Recall that $\mcX_{d,e}$ and $\mcX_{d+e}$ are both quotient stacks of smooth quasi-projective varieties on which the one-parameter subgroup $\delta_{d+e}$ acts trivially. 

            We first observe that $q^* (\mcF \boxtimes \mcG)$ has pure scalar weight $N + M$. Indeed, this can be checked on Schur bundle generators $\mcF = \mcE_{\lambda}$ and $\mcG = \mcE_{\mu}$ for $\abs{\lambda} = N$ and $\abs{\mu} = M$. Then
            \[ q^* (\mcE_{\lambda} \boxtimes \mcE_{\mu}) \cong \bigotimes_{i \in Q_0} (\bbS_{\lambda^{(i)}} \mcS_i \otimes \bbS_{\mu^{(i)}} \mcQ_i),\]
            where both $\mcS_i$ and $\mcQ_i$ have pure scalar weight $1$. The assertion then follows from the homogeneity of Schur functors and Lemma~\ref{lem:weights_and_sheaf_functors} (1).
            
            On the other hand, the universal quotient bundle $\mcQ_j$ has rank $e_j$, so its determinant has pure scalar weight $e_j$. It follows from another application of Lemma~\ref{lem:weights_and_sheaf_functors} that the Hall twist $\mcL_{d,e}$ has pure scalar weight $-\chi_Q (d,e)$, and hence $q^* (\mcF \boxtimes \mcG) \otimes \mcL_{d,e}$ has pure scalar weight $N + M - \chi_Q (d,e)$. Finally, $p_*$ preserves scalar weights by Lemma~\ref{lem:weights_and_sheaf_functors} (2), so \eqref{eq:Heisenberg_grading_1} follows.

            It remains to translate \eqref{eq:Heisenberg_grading_1} into the Heisenberg grading. Observe that
            \[ b(d+e) - b(d) - b(e) = d\cdot e = \chi_Q (d,e) + A_Q (d,e).\]
            Then
            \[\begin{aligned}
                \mcC_{u^d c^N} \star \mcC_{u^e c^M} &= \mcC_{d,N-b(d)} \star \mcC_{e, M-b(e)} \\
                &\subseteq \mcC_{d+e, N+M-b(d)-b(e)-\chi_Q (d,e)} \\
                &= \mcC_{d+e, N+M+A_Q (d,e) - b(d+e)} = \mcC_{u^{d+e} c^{N+M+A_Q (d,e)}} = \mcC_{u^d c^N u^e c^M}.
            \end{aligned}\]
        \end{proof}

        \subsection{Categorification} 

        Let $\alpha, \beta \in \mcH_Q$ be homogeneous classes of degrees $d$ and $e$, respectively.
        Recall from \cite[\S 2.2]{KoSo} that the shuffle product in the CoHA is defined by 
        \begin{equation}\label{eq:coha_product}
            \alpha \cdot \beta = p_*^H q^* (\alpha \boxtimes \beta).
        \end{equation}
        The goal of this section is to construct an injective ring homomorphism
        \[ \mcH_Q \hookrightarrow K_0 (\mcC_Q)\]
        that is an isomorphism when $Q$ is acyclic.
        This will be done in several steps. First, we will construct a ring homomorphism
        \begin{equation}\label{eq:cat_into_1}
            \mcH_Q \to \bigoplus_d K_0 (\mcX_d).
        \end{equation}
        The definition of the map will be straightforward, but checking that it preserves the multiplication is rather lengthy. 
        We will reduce this to a comparison of integration in Betti cohomology and in $K$-theory on a single Grassmannian.
        Afterwards, it will be easy to check that \eqref{eq:cat_into_1} is injective and has image generated by the Schur bundle classes $[\mcE_{\lambda}]$. Remark~\ref{rem:summands_are_not_needed} then implies that \eqref{eq:cat_into_1} factors through an injection into $K_0 (\mcC_Q)$,
        \[ \mcH_Q \hookrightarrow K_0 (\mcC_Q) \to \bigoplus_d K_0 (\mcX_d). \]
        To complete the proof of Theorem~\ref{thm:main}, we first construct a ring retraction of the first arrow.
        Afterwards, it only remains to show that the first arrow is surjective when $Q$ is acyclic. 
        We do this by showing that the Schur bundle classes form a $\Z$-basis of $K_0 (\mcC_Q)$. Crucially, only this last step uses acyclicity.

        \vspace{0.07in}
        
        Let $V$ be a complex vector space of dimension $n = a + b$. Let $\mcS$ and $\mcQ$ be the universal subbundle and quotient bundle, respectively, of $\Gr (a,V)$. 
        For a polynomial $P \in \Z [x_1, \ldots, x_a, y_1, \ldots, y_b]$, we associate a class $c(P)$ in $H_{\GL (V)}^{*} (\Gr (a,V))$ by mapping $x_i$ to the $\GL (V)$-equivariant Chern class $c_i (\mcS)$ and $y_j$ to the $\GL (V)$-equivariant Chern class $c_j (\mcQ)$. This defines a ring homomorphism
        \[ c: \Z [x_1, \ldots, x_a, y_1, \ldots, y_b] \to H_{\GL (V)}^{*} (\Gr (a,V)). \]
        Likewise, we associate a class $\Lambda (P)$ in $K_0^{\GL (V)} (\Gr (a,V))$ by mapping $x_i$ to $[\bigwedge^i \mcS]$ and $y_j$ to $[\bigwedge^j \mcQ]$. This defines a ring homomorphism
        \[ \Lambda : \Z [x_1, \ldots, x_a, y_1, \ldots, y_b] \to K_0^{\GL (V)} (\Gr (a,V)).\]

        Since $\Gr (a,V)$ is smooth and proper of complex dimension $ab$, integration along the fiber gives rise to the  Gysin map 
        \[ \int_{\Gr (a,V)}^H : H_{\GL (V)}^{*} (\Gr (a,V)) \to H_{\GL (V)}^{* -2ab} (\pt) . \]
        Properness also gives a pushforward in $\GL (V)$-equivariant $K$-theory
        \[ \int_{\Gr (a,V)}^K : K_0^{\GL (V)} (\Gr (a,V)) \to K_0^{\GL (V)} (\pt). \]
        Finally, let $\mcV$ be the universal bundle on $\BGL (V)$ and define a ring homomorphism
        \[ \tau_V : H_{\GL (V)}^{*} (\pt) \to K_0^{\GL (V)} (\pt), \qquad c_i (\mcV) \mapsto [\textstyle\bigwedge^i V]. \]
        
        \begin{lem}\label{lem:integrating_Grassmannian_classes}
            For every polynomial $P$ as above, we have
            \begin{equation}\label{eq:integrating_Grassmannian_classes_1}
                \int_{\Gr (a,V)}^K \left( [(\det \mcQ)^{-a} ] \cdot \Lambda (P)\right) = \tau_V \left( \int_{\Gr (a,V)}^H c (P) \right).
            \end{equation}
        \end{lem}
        \begin{proof}
            The general strategy will be to compute both sides of \eqref{eq:integrating_Grassmannian_classes_1} using the Atiyah--Bott integration formula~\cite[(3.8)]{AtBo} and its $K$-theoretic analogue~\cite[Théorème 3.5]{Tho}. 
            We recall both statements here. Let a torus $T$ act on a smooth proper complex variety $X$ with a finite set $X^T$ of fixed points. 
            For each $p \in X^T$, we will write $\iota_p : \pt \to X$ for the $T$-equivariant inclusion of $p$ into $X$. 
            The Atiyah--Bott integration formula states that for $\alpha \in H_T^* (X)$, 
            \begin{equation}\label{eq:integrating_Grassmannian_classes_2}
                \int_X^H \alpha = \sum_{p \in X^T} \frac{\iota_p^* \alpha}{e_T (T_p X)} \in H_T^* (\pt)_{\loc} := \operatorname{Frac}(H_T^* (\pt))  ,         
            \end{equation}
            where $e_T (T_p X)$ is the $T$-equivariant Euler class of $T_p X$. The $K$-theoretic localization formula states that for $\xi \in K_0^T (X)$, 
            \begin{equation}\label{eq:integrating_Grassmannian_classes_3}
                \int_X^K \xi = \sum_{p \in X^T} \frac{\iota_p^* \xi}{ \lambda_{-1} (T_p^* X)} \in K_0^T (\pt)_{\loc} := \operatorname{Frac} (K_0^T (\pt)), \qquad \lambda_{-1} (T_p^* X) = \sum_k (-1)^k [\textstyle\bigwedge^k T_p^* X].
            \end{equation}

            Fix a basis $v_1, \ldots, v_n$ of $V$ and use it to identify the diagonal torus $T$ with $\G_m^{\times n}$.
            In these coordinates, we can define characters $z_i : T \to \G_m$ by $\operatorname{diag} (t_1, \ldots, t_n) \mapsto t_i$. 
            This induces a trivialization $K_0^T (\pt) = \Z [z_1^{\pm 1}, \ldots, z_n^{\pm 1}]$. Let $u_i$ be the first Chern class of the line bundle on $BT$ associated with $z_i$. Then $H_T^* (\pt) = \Z [u_1, \ldots, u_n]$. The assignment $u_i \mapsto z_i$ defines an injective ring homomorphism $\tau_T : H_T^* (\pt) \hookrightarrow K_0^T (\pt)$ such that $\res_T^{\GL (V)} \circ \tau_V = \tau_T \circ \res_T^{\GL (V)}$.
            
            The $T$-fixed points of $\Gr (a,V)$ are the coordinate $a$-planes. Fix such a plane,
            \[ p_I = \operatorname{span}_{\C} (v_i : i \in I) \text{ for } I \subseteq \{1, \ldots, n\} \text{ of size } a. \]
            Write $J = I^c$. For any tuple of variables $w = (w_1, \ldots, w_n)$, we will write
            \[ P_I (w) = P (e_1 (w_I), \ldots, e_a (w_I), e_1 (w_J), \ldots, e_b (w_J) ), \qquad\text{where} \qquad e_i (w_I) = \sum_{\substack{K \subseteq I \\ \abs{K} = i}} \prod_{k \in K} w_k.  \]
            In other words, $e_i (w_I)$ is the $i$th elementary symmetric polynomial in the variables $w_j$ for $j \in I$. 
            Let $\iota_{p_I} : \pt \to \Gr (a,V)$ be the $T$-equivariant inclusion of $p_I$ into the Grassmannian.
            The coordinate lines indexed by $I$ span the subspace $p_I \subseteq V$, and the images of those indexed by $J$ span the quotient $V/p_I$. It can be checked from the definitions that
            \[ \iota_{p_I}^* \res_T^{\GL (V)} c(P) = P_I (u) \qquad \text{and}\qquad \iota_{p_I}^* \res_T^{\GL (V)} \Lambda (P) = P_I (z).  \]
            The restriction of the $(-a)$-twisted determinant line bundle can be computed directly,
            \[ \iota_{p_I}^* \res_T^{\GL (V)} \left[ (\det \mcQ)^{-a} \right] = \bigl( \prod_{j \in J} z_j \bigr)^{-a}. \]

            The tangent space of $\Gr(a, V)$ at $p_I$ is given by $T_{p_I} \Gr (a,V) = \Hom (\mcS_{p_I}, \mcQ_{p_I})$. The $T$-weights on the tangent and cotangent spaces are $z_j/z_i$ and $z_i/ z_j$, respectively, for $i \in I$ and $j \in J$. The $T$-equivariant Betti and $K$-theoretic Euler classes at $p_I$ are, therefore, 
            \[ e_T (T_{p_I} \Gr (a,V)) = \prod_{i \in I, j \in J} (u_j - u_i) \qquad\text{and}\qquad \lambda_{-1} (T_{p_I}^* \Gr (a,V)) = \prod_{i \in I, j \in J} (1-z_i/z_j). \]
            On the one hand, by \eqref{eq:integrating_Grassmannian_classes_2}, we have that
            \begin{equation}\label{eq:integrating_Grassmannian_classes_4}
                \res_T^{\GL (V)} \int_{\Gr (a,V)}^H c (P) = \sum_{I} \frac{P_I (u)}{\prod_{i \in I, j\in J} (u_j - u_i)}.
            \end{equation}
            On the other hand, by \eqref{eq:integrating_Grassmannian_classes_3}, we have that
            \begin{equation}\label{eq:integrating_Grassmannian_classes_5}
                \res_T^{\GL (V)} \int_{\Gr (a,V)}^K \bigl( [(\det \mcQ)^{-a}] \cdot \Lambda (P) \bigr) = \sum_{I} \frac{( \prod_{j \in J} z_j)^{-a} P_I (z)}{\prod_{i \in I, j\in J} (1-z_i/z_j)} = \sum_{I} \frac{P_I (z)}{\prod_{i \in I, j\in J} (z_j - z_i)}.
            \end{equation}

            Note that $\tau_T$ extends to an isomorphism of fraction fields $\tilde{\tau}_T : \Q(u_1, \ldots, u_n) \stackrel{\sim}{\to} \Q (z_1, \ldots, z_n)$.
            The two expressions in \eqref{eq:integrating_Grassmannian_classes_4} and \eqref{eq:integrating_Grassmannian_classes_5} agree in $K_0^T (\pt)_{\loc}$ after applying $\tilde{\tau}_T$ to the Betti side.   
            Although we established this equality after localization, both sides in fact belong to $K_0^T (\pt)$. The injectivity of 
            \[ K_0^{\GL (V)} (\pt) \hookrightarrow K_0^T (\pt) \hookrightarrow K_0^T (\pt)_{\loc} \]
            then yields \eqref{eq:integrating_Grassmannian_classes_1}.
        \end{proof}

        \vspace{0.08in}

        Let $\iota_d : BG_d \to \mcX_d$ be the inclusion of the residual gerbe of the  dimension-$d$ representation of $Q$ whose arrow maps are all zero. Let $\pi_d : \mcX_d \to BG_d$ be the map that forgets the arrow maps. Note that $\pi_d \circ \iota_d = \id_{BG_d}$. We define a ring homomorphism
        \[ \tau_d : H_{G_d}^* (\pt) \hookrightarrow K_0^{G_d} (\pt), \qquad c_k (\mcV_j) \mapsto [\textstyle \bigwedge^k \mcV_j].\]
        We obtain the following comparison map from Betti cohomology to $K$-theory for $\mcX_d$,
        \[ \Phi_d : H^* (\mcX_d) \stackrel{\iota_d^*}{\to} H_{G_d}^* (\pt) \stackrel{\tau_d}{\hookrightarrow} K_0^{G_d} (\pt) \stackrel{\pi_d^*}{\to} K_0 (\mcX_d). \]
        It is not hard to see that $\Phi_d$ is injective. Indeed, the morphisms $\pi_d^*$ and $\iota_d^*$ on Betti cohomology are isomorphisms since $R_d$ contracts $G_d$-equivariantly to the origin. Likewise, on the $K$-theory side, $\pi_d^*$ and $\iota_d^*$ are isomorphisms by equivariant vector bundle invariance.

        \begin{prop}\label{prop:compat_with_multn}
            Let $\alpha \in H^* (\mcX_d)$ and $\beta \in H^* (\mcX_e)$. Then  
            \[ \Phi_{d+e} (\alpha \cdot \beta) = \Phi_d (\alpha) \star \Phi_e (\beta). \]
            As a result, $\bigoplus_d \Phi_d$ defines a ring homomorphism
            \[ \Phi = \bigoplus_d \Phi_d : \mcH_Q \to \bigoplus_d K_0 (\mcX_d). \]
        \end{prop}
        \begin{proof}
            By the definitions of the CoHA product \eqref{eq:coha_product} and of twisted Hall convolution \eqref{eq:tw_conv}, the identity to prove in $K_0 (\mcX_{d+e})$ is
            \[ \pi_{d+e}^* \tau_{d+e} \iota_{d+e}^* (p_*^H q^* (\alpha \boxtimes \beta)) = p_*^K ([\mcL_{d,e}] \cdot q^* (\Phi_d (\alpha) \boxtimes \Phi_e (\beta))). \]

            Set $V_i = \C^{d_i+e_i}$, $G = G_{d+e}$, $R = R_{d+e}$, and $F = \prod_i \Gr(d_i,V_i)$. We write $\mcS_i$ and $\mcQ_i$ for the bundles on $F$ pulled back from the tautological subbundle and quotient bundle on $\Gr(d_i,V_i)$, respectively. 

            Define $\Sym_{d,e}$ to be the polynomial ring over $\Z$ in the variables $x_{k,i}$ and $y_{\ell,i}$, where $i \in Q_0$, $1 \leq k \leq d_i$, and $1 \leq \ell \leq e_i$. 
            As in Lemma~\ref{lem:integrating_Grassmannian_classes}, we define ring homomorphisms
            \[ c : \Sym_{d,e} \to H_G^* (F), \qquad x_{k,i} \mapsto c_k (\mcS_i), \qquad y_{\ell, i} \mapsto c_{\ell} (\mcQ_i), \]
            \[ \Lambda : \Sym_{d,e} \to K_0^G (F), \qquad x_{k,i}\mapsto [ \textstyle \bigwedge^k \mcS_i ], \qquad y_{\ell, i} \mapsto [\textstyle  \bigwedge^{\ell} \mcQ_i]. \]

            Let $\mcV_i^{(d)}$ denote the universal bundle of rank $d_i$ on $BG_d$, and similarly for $e$. Under the identification
            \[ \Sym_{d,e} \stackrel{\sim}{\to} H_{G_d \times G_e}^* (\pt), \qquad x_{k,i} \mapsto c_k (\mcV_i^{(d)}), \qquad y_{\ell, i} \mapsto c_{\ell} (\mcV_i^{(e)}), \]
            let $B \in \Sym_{d,e}$ be the polynomial corresponding to $\iota_d^* \alpha \boxtimes \iota_e^* \beta \in H_{G_d \times G_e}^* (\pt)$. 

            Recall that $k : Z \hookrightarrow R \times F$ is the incidence embedding and $s = \pr_F \circ k$, see the proof of Proposition~\ref{prop:conv_preserves_poly}. 
            At vertex $i$, the subrepresentation and quotient classified by $q$ have underlying bundles $s^* \mcS_i$ and $s^* \mcQ_i$, respectively. Hence, it follows from the definitions that
            \[ q^* (\alpha \boxtimes \beta) = s^* c (B) \qquad\text{and}\qquad q^* (\Phi_d (\alpha) \boxtimes \Phi_e (\beta)) = s^* \Lambda (B). \]

            Recall that $N = \bigoplus_{h : i \to j} \mc{H}om (\mcS_i , \mcQ_j)$. On the Betti side, we have
            \begin{equation}\label{eq:compat_with_mult_1}
                \alpha \cdot \beta = p_*^H s^* c(B) =  (\pr_{R})_*^H (\pr_F^* c(B) \cdot k_*^H 1_Z) = (\pr_{R})_*^H (\pr_F^* (c(B) \cdot c_{\operatorname{top}}( N ))) = \pi_{d+e}^* \int_F^H \bigl( c (B) \cdot c_{\operatorname{top}} (N) \bigr),
            \end{equation}
            where the second equality follows from the projection formula, the third from Lemma~\ref{lem:pushforward_in_Z}, and the last from base change.

            In $K$-theory, we first define a line bundle on $F$ by $L_F = \bigotimes_j (\det \mcQ_j)^{-\chi_Q (d, \epsilon_j)}$. Clearly, $s^* L_F \cong \mcL_{d,e}$.
            The same argument as in \eqref{eq:compat_with_mult_1}, using Lemma~\ref{lem:pushforward_in_Z} and flat base change along $\pi_{d+e}$,  yields
            \begin{equation}\label{eq:compat_with_mult_2}
                \Phi_d (\alpha) \star \Phi_e (\beta) = \pi_{d+e}^* \int_F^K ([L_F] \cdot \Lambda (B) \cdot \lambda_{-1} (N^{\vee})).
            \end{equation}

            To apply Lemma~\ref{lem:integrating_Grassmannian_classes}, we construct a polynomial $P \in \Sym_{d,e}$ such that
            \begin{equation}\label{eq:compat_with_mult_3}
               c(P) = c(B) c_{\operatorname{top}} (N) \qquad\text{and}\qquad [L_{\Gr}] \Lambda (P) = [L_F] \Lambda (B) \lambda_{-1} (N^{\vee}),  
            \end{equation}
            where $L_{\Gr} = \bigotimes_j (\det \mathcal{Q}_j)^{-d_j}$. Recall from the proof of Proposition~\ref{prop:conv_preserves_poly} that $L_F \cong L_{\Gr} \otimes L'$, where $L' = \bigotimes_{h : i \to j} (\det \mcQ_j)^{d_i}$.
            The Betti identity in \eqref{eq:compat_with_mult_1} suggests how to choose $P$. We identify  
            \[ \Sym_{d,e} \cong \bigotimes_i \Z [ X_{1,i}, \ldots, X_{d_i, i}, Y_{1,i}, \ldots, Y_{e_i, i} ]^{S_{d_i} \times S_{e_i}} \]
            by sending $x_{k,i}$ to the $k$th elementary symmetric polynomial in the $X_{u,i}$ variables and $y_{\ell, i}$ to the $\ell$th elementary symmetric polynomial in the  $Y_{v,i}$ variables.
            For each arrow $h : i \to j$, put $N_h = \mc{H}om (\mcS_i, \mcQ_j) = \mcS_i^{\vee} \otimes \mcQ_j$ and define
            \[D_h = \prod_{u=1}^{d_i} \prod_{v=1}^{e_j} (Y_{v,j} - X_{u,i}) \in \Sym_{d,e}.\]
            By the splitting principle, we may compute $c (D_h)$ by taking $X_{u,i}$ and $Y_{v,j}$ to be the Chern roots of $\mcS_i$ and $\mcQ_j$, respectively.
            The differences $Y_{v,j} - X_{u,i}$ are then the Chern roots of $N_h$, so $c (D_h) = c_{\operatorname{top}} (N_h)$. 
            On the other hand, to compute $\Lambda (D_h)$, we take $X_{u,i}$ and $Y_{v,j}$ to be the classes of the corresponding line bundles. We then obtain
            \begin{align*}
                \Lambda (D_h) &= \prod_{u=1}^{d_i} \prod_{v=1}^{e_j} (Y_{v,j} - X_{u,i}) \\
                &= \left( \prod_{v=1}^{e_j} Y_{v,j} \right)^{d_i} \prod_{u=1}^{d_i} \prod_{v=1}^{e_j} (1 - X_{u,i} / Y_{v,j}) \\
                &= \left[ (\det \mcQ_j)^{d_i} \right] \cdot \lambda_{-1} (N_h^{\vee}).
            \end{align*}
            We can then set $P = B \prod_{h : i \to j} D_h$, and our calculations yield
            \[ c (P) = c(B) \cdot c_{\operatorname{top}} (N) \qquad\text{and}\qquad \Lambda (P) = [L'] \cdot \Lambda (B) \cdot \lambda_{-1} (N^{\vee}). \]
            Multiplying the second equality by $[L_{\Gr}]$ gives \eqref{eq:compat_with_mult_3}.
            
            Finally, Lemma~\ref{lem:integrating_Grassmannian_classes} applies to $F$ by the Künneth formula. Indeed, every polynomial in $\Sym_{d,e}$ is a sum of products $\prod_i P_i$, where $P_i$ only involves the variables associated with vertex $i$. We can then apply the lemma to each $P_i$ and use linearity. This allows us to compute
            \begin{align*}
                \Phi_{d+e} (\alpha \cdot \beta) &= \pi_{d+e}^* \tau_{d+e} \iota_{d+e}^* \pi_{d+e}^* \int_F^H \bigl( c(B) \cdot c_{\operatorname{top}} (N) \bigr) \\
                &= \pi_{d+e}^* \tau_{d+e} \int_F^H c(P) \\
                &= \pi_{d+e}^* \int_F^K \bigl( [L_{\Gr}] \cdot \Lambda (P) \bigr) \\
                &= \pi_{d+e}^* \int_F^K \bigl( [L_F] \cdot \Lambda (B) \cdot \lambda_{-1} (N^{\vee}) \bigr) \\
                &= \Phi_d (\alpha) \star \Phi_e (\beta).
            \end{align*}
            The first equality follows from \eqref{eq:compat_with_mult_1}. The second uses $\pi_{d+e} \circ \iota_{d+e} = \id$ and \eqref{eq:compat_with_mult_3}. The last three equalities follow from Lemma~\ref{lem:integrating_Grassmannian_classes}, \eqref{eq:compat_with_mult_3}, and \eqref{eq:compat_with_mult_2}, respectively.
        \end{proof}

        \vspace{0.08in}
        
        We have now constructed an injective ring homomorphism
        \[ \Phi : \mcH_Q \hookrightarrow \bigoplus_d K_0 (\mcX_d). \]
        We next determine the image of $\Phi$ and compute $\Phi (u_{i,r})$. To do so, it is convenient to identify
        \[ K_0^{G_d} (\pt) = R (G_d) \qquad\text{and}\qquad H_{G_d}^* (\pt) \cong R_{\poly} (G_d). \]
        Under these identifications, $\tau_d$ becomes the obvious inclusion.
        Therefore the degree-$d$ part of the image of $\Phi$ is $\pi_d^* R_{\poly} (G_d)$. More explicitly, for $\lambda$ with $\ell (\lambda^{(i)}) \leq d_i$, write $V_d = (V_i)_{i \in Q_0}$ and define $\bbS_{\lambda} (V_d) = \bigotimes_i \bbS_{\lambda^{(i)}} (V_i)$. Then $\mcE_{\lambda} \cong \pi_d^* \bbS_{\lambda} (V_d)$, and so the image of $\Phi$ is spanned by the classes $[\mcE_{\lambda}]$. 

        \begin{lem}\label{lem:0_restr_of_Eir}
            For all $i \in Q_0$ and $r \in \N$, we have
            \[ \Phi (u_{i,r}) = [E_{i,r}]. \]
        \end{lem}
        \begin{proof}
            Let $U$ be the standard one-dimensional representation of $G_{\epsilon_i} = \GL_1$. Recall that $\mcV_i = \pi_{\epsilon_i}^* U$.
            Since $\pi_{\epsilon_i} \circ \iota_{\epsilon_i} = \id$, 
            \[ \iota_{\epsilon_i}^* u_{i,r} = \iota_{\epsilon_i}^* c_1 (\mcV_i)^r = c_1 (U)^r. \]
            As a result,
            \[ \Phi (u_{i,r}) = \pi_{\epsilon_i}^* \tau_{\epsilon_i} (c_1 (U)^r) = \pi_{\epsilon_i}^* [U^{\otimes r}] = [\mcV_i^{\otimes r}] = [E_{i,r}]. \]
        \end{proof}

        \vspace{0.08in}

        Let $j_d : \mcC_d \hookrightarrow \Perf (\mcX_d)$ denote the inclusion functor. Since twisted Hall convolution preserves polynomial complexes, there is an induced ring homomorphism
        \[ J : K_0 (\mcC_Q) \to \bigoplus_d K_0 (\mcX_d). \]
        For each dimension vector $d$, let $S_d$ be the subgroup of $K_0 (\mcC_d)$ spanned by the Schur bundle classes $[\mcE_{\lambda}]$.
        By Remark~\ref{rem:summands_are_not_needed}, $S_d \star S_e \subseteq S_{d+e}$, and so $S_Q = \bigoplus_d S_d$ is a subring of $K_0 (\mcC_Q)$.

        We claim that the restriction of $J$ to $S_Q$ is injective. For each $\lambda$, let $U_{\lambda}$ be the irreducible polynomial $G_d$-representation corresponding to $\mcE_{\lambda}$. The composition
        \[\begin{tikzcd}
        K_0 (\mcC_d) \arrow[r, "K_0 (j_d)"] & K_0 (\mcX_d) \arrow[r, "\iota_d^*", "\sim"'] & K_0^{G_d} (\pt) = R(G_d)
        \end{tikzcd}\]
        takes $[\mcE_{\lambda}]$ to $[U_{\lambda}]$. The latter classes are linearly independent since the representations $U_{\lambda}$ are distinct irreducible representations.

        Since $J(S_Q)$ is the image of $\Phi$, we obtain an injective ring homomorphism
        \begin{equation}\label{eq:categorification_1}
           \Phi : \mcH_Q \stackrel{\sim}{\to} S_Q \hookrightarrow K_0 (\mcC_Q), \qquad u_{i,r} \mapsto [E_{i,r}].
        \end{equation}
        
        The CoHA is $H_Q^+$-graded\footnote{Our convention for the Heisenberg grading differs slightly from that of \cite[\S 2.7]{KoSo}. In dimension vector $d$, our central exponent is $N = k/2 + b(d)$, where $k$ denotes the cohomological degree in their convention. } by
        \[ (\mcH_Q)_{u^d c^N}=  H^{2(N-b(d))} (\mcX_d), \]
        where $b(d)$ is defined as in \eqref{eq_B_D}.
        Let $X_i$ denote the tuple of Chern roots of $\mcV_i$ and write
        \[ s_{\lambda} = \prod_{i \in Q_0} s_{\lambda^{(i)}} (X_i) \in H^{2 \abs{\lambda}} (\mcX_d)\]
        for the product of the corresponding Schur polynomials. By the Schur character formula and the definition of $\tau_d$, we have that $\Phi (s_{\lambda}) = [\mcE_{\lambda}]$.
        Since $\mcE_{\lambda}$ has pure scalar weight $\abs{\lambda}$, both $s_{\lambda}$ and $[\mcE_{\lambda}]$ have Heisenberg degree $u^d c^{\abs{\lambda} + b(d)}$.
        Moreover, since the classes $s_{\lambda}$ form a $\Z$-basis of $H^* (\mcX_d)$ for each $d$, it follows that $\Phi$ is $H_Q^+$-graded.
        
        We conjecture that $S_Q = K_0 (\mcC_Q)$ for every finite quiver $Q$, and hence that $\Phi : \mcH_Q \to K_0 (\mcC_Q)$ is actually an isomorphism of $H_Q^+$-graded rings. This conjecture is equivalent to the assertion that the Schur bundle classes $[\mcE_{\lambda}]$ form a $\Z$-basis of $K_0 (\mcC_d)$ for every dimension vector $d$.

        \begin{remark}
            The assertion that $S_Q = K_0 (\mcC_Q)$ is equivalent to the injectivity of $J$. Indeed, the restriction functor $\iota_d^* : \Perf (\mcX_d) \to D^b \Rep_{\fd} (G_d)$ takes each Schur bundle $\mcE_{\lambda}$ to the corresponding irreducible polynomial representation $U_{\lambda}$. 
            It then follows that $\iota_d^* (\mcC_d) \subseteq D^b \Rep_{\poly} (G_d)$. As a result, under the identification $K_0 (\mcX_d) \cong R (G_d)$, the image of $K_0 (j_d)$ is precisely $R_{\poly} (G_d)$. In particular, the image of $J$ is $J (S_Q)$. Since $J$ is injective on $S_Q$, this gives a decomposition of abelian groups
            \[ K_0 (\mcC_Q) = S_Q \oplus \ker J. \]
            Moreover, since $J (K_0 (\mcC_Q)) = J (S_Q)$, the projection onto $S_Q$ in this decomposition is
            \[ (J\vert_{S_Q})^{-1} \circ J : K_0 (\mcC_Q) \to S_Q, \]
            which is a ring homomorphism. In particular, the injection in \eqref{eq:categorification_1} is split.
        \end{remark}

        For the remainder of this subsection, we assume that $Q$ is acyclic and prove the conjecture in this case.
        In light of Theorem~\ref{thm:Heisenberg_grading}, it suffices to show that the Schur bundle classes $[\mcE_{\lambda}]$ for $\abs{\lambda} = N$ form a $\Z$-basis of $K_0 (\mcC_{d,N} )$. The advantage is that for fixed $d$ and $N$, there are only finitely many such labels $\lambda$.

        Since $Q$ is acyclic, we can pick a nonnegative integer $h_i$ for each vertex $i \in Q_0$ such that $h_i < h_j$ for every arrow $i \to j$.
        For each label $\lambda$, define its height by
        \[ h_{\lambda} = \sum_i h_i \abs{\lambda^{(i)}}.\]

        \begin{lem}\label{lem:Hom_vanishing_for_Schur_bundles}
            Assume that $Q$ is acyclic. For any labels $\lambda$ and $\mu$ in dimension $d$, the space $\Hom (\mcE_{\lambda}, \mcE_{\mu})$ is finite dimensional. Moreover, if $h_{\mu} \leq h_{\lambda}$, then 
            \[ \Hom (\mcE_{\lambda}, \mcE_{\mu}) \cong \begin{cases} \C & \text{if }\lambda = \mu, \\ 0 & \text{otherwise}.  \end{cases} \]
        \end{lem}
        \begin{proof}
            Let $U_{\lambda}$ and $U_{\mu}$ be the corresponding irreducible polynomial $G_d$-representations, so that $\mcE_{\lambda}$ is the $G_d$-equivariant bundle $R_d \times U_{\lambda}$.
            We then have
            \[
                \Hom (\mcE_{\lambda}, \mcE_{\mu}) = \Hom_{G_d} (U_{\lambda}, \C [R_d] \otimes U_{\mu}).
            \]
            In other words, a morphism $\mcE_{\lambda} \to \mcE_{\mu}$ corresponds to a $G_d$-equivariant polynomial map $f : R_d \to \Hom_{\C} (U_{\lambda}, U_{\mu})$.

            Consider the cocharacter $\gamma : \G_m \to G_d$ given by $t \mapsto (t^{h_i} \id_{V_i})_{i \in Q_0}$.
            Let $A = (A_h)_{h \in Q_1} \in R_d$. Since $h_i < h_j$ for every arrow $h : i \to j$, the family $A(t) = \gamma (t) A = (t^{h_j - h_i} A_h)_{h \in Q_1}$ extends to a polynomial family parametrized by $\A^1$ satisfying $A (0) = 0$ and $A(1) = A$.
            By $G_d$-equivariance,
            \begin{equation}\label{eq:Hom_vanishing_for_Schur_bundles_1}
                f (A(t)) = t^{h_{\mu} - h_{\lambda}} f(A)
            \end{equation}
            for every $t \in \G_m$. 

            We can make $\C  [R_d]$ into a graded ring by placing $\Hom (V_i, V_j)^{\vee}$ in degree $h_j - h_i$ for each arrow $i \to j$.
            Then \eqref{eq:Hom_vanishing_for_Schur_bundles_1} implies that $f \in \C[R_d]_{h_{\mu} - h_{\lambda}} \otimes \Hom_{\C} (U_{\lambda}, U_{\mu})$.
            This space is finite dimensional, which proves the first claim. Moreover, if $h_{\mu} < h_{\lambda}$, then $\C [R_d]_{h_{\mu} - h_{\lambda}} = 0$, so $f = 0$.
            If $h_{\mu} = h_{\lambda}$, then $f$ is constant and corresponds to a morphism of $G_d$-representations $U_{\lambda} \to U_{\mu}$. The claim now follows from Schur's lemma.
        \end{proof}
        
        \begin{lem}\label{lem:Ext_vanishing_for_Schur_bundles}
            Let $Q$ be a finite quiver. For all labels $\lambda$ and $\mu$ in dimension $d$ and all $n \neq 0$, we have
            \[ \Ext^n (\mcE_{\lambda}, \mcE_{\mu}) = 0. \]
        \end{lem}
        \begin{proof}
            For $n < 0$, the vanishing follows because both $\mcE_{\lambda}$ and $\mcE_{\mu}$ are concentrated in cohomological degree $0$. Assume $n > 0$.
            Let $U_{\lambda}$ be the corresponding polynomial $G_d$-representation, so that $\mcE_{\lambda}$ is the $G_d$-equivariant bundle $R_d \times U_{\lambda}$.
            For any $G_d$-equivariant quasi-coherent sheaf $\mcF$ on $R_d$, there is a natural isomorphism
            \[ \Hom (\mcE_{\lambda}, \mcF) \cong \Hom_{G_d} (U_{\lambda}, \Gamma (R_d, \mcF)). \]
            Observe that $\Gamma (R_d, -)$ is exact since $R_d$ is affine and $\Hom_{G_d} (U_{\lambda}, -)$ is exact since $G_d$ is reductive over $\C$. 
            As a result,  $\Hom (\mcE_{\lambda}, -)$ is exact on the category of quasi-coherent sheaves on $\mcX_d$. The asserted vanishing of $\Ext^n$ readily follows.
        \end{proof}

        \begin{lem}\label{lem:kernel_obstruction}
            Assume that $Q$ is acyclic. For every $d \in \N^{Q_0}$ and $N \in \N$, the Schur bundle classes $[\mcE_{\lambda}]$ with $\abs{\lambda} = N$ form a $\Z$-basis of $K_0 (\mcC_{d,N})$. 
            As a result, $S_d = K_0 (\mcC_d)$.
        \end{lem}
        \begin{proof}
            Order the finitely many labels $\lambda$ with $\abs{\lambda} = N$ by increasing height $h_{\lambda}$, breaking ties arbitrarily.
            By Lemmas~\ref{lem:Hom_vanishing_for_Schur_bundles} and \ref{lem:Ext_vanishing_for_Schur_bundles}, the corresponding Schur bundles $\mcE_{\lambda}$ form an exceptional collection in $\mcC_{d,N}$. Moreover, these lemmas imply that $\mcC_{d,N}$ is of finite type, so the subcategory generated by each exceptional object is admissible.
            Since the Schur bundles generate $\mcC_{d,N}$ as a thick category, we obtain a semiorthogonal decomposition whose components are equivalent to $\Perf (\pt)$.
            The claim now follows from additivity of the Grothendieck group with respect to semiorthogonal decompositions (cf. \cite[\S 5.1]{Kel}).
        \end{proof}

        Since $S_d = K_0 (\mcC_d)$ for acyclic quivers by Lemma~\ref{lem:kernel_obstruction}, the map \eqref{eq:categorification_1} becomes an isomorphism of $H_Q^+$-graded rings
        \begin{equation}\label{eq:categorification_2}
            \Phi : \mcH_Q \stackrel{\sim}{\to} K_0 (\mcC_Q), \qquad u_{i,r} \mapsto [E_{i,r}].
        \end{equation}
        This completes the proof of Theorem~\ref{thm:main}. Theorem~\ref{thm:heisenberg} follows from Theorem~\ref{thm:Heisenberg_grading} and the compatibility of $\Phi$ with the $H_Q^+$-grading, explained after \eqref{eq:categorification_1}.
        
        \subsection{Categorified Relations}
        
        Unless otherwise stated, we assume throughout this subsection that $Q$ is acyclic and enumerate the vertices $1, \ldots, \abs{Q_0}$ so that $i < j$ for every arrow $i \to j$.
        Fix $i \in Q_0$. Our first goal is to compute a convolution of the form
        \[ E_{i,r} \star E_{i,s}.\]
        Note that $E_{i,r}, E_{i,s} \in \mcC_{\epsilon_i}$. 

        \begin{prop}\label{prop:vertex_identities}
            For every $i \in Q_0$ and $r \geq 0$, we have $E_{i,r} \star E_{i,r} = 0$. For $0 \leq r < s$, we have
            \[ E_{i,s} \star E_{i,r} \cong (E_{i,r} \star E_{i,s})[-1].\]
        \end{prop}
        \begin{proof}
            The computation is identical to \eqref{eq:A1_relations}. The key observation is that the Hall convolution only occurs at the vertex $i$, and since $Q$ is acyclic, there are no loops at $i$. As a result, for the purposes of the computation, we could simply replace $Q$ by the $A_1$ quiver.
        \end{proof}

        \begin{cor}\label{cor:hearts_cannot_exist}
            Let $Q$ be any finite quiver with a loopless vertex. 
            Then $\mcC_Q$ does not admit a bounded $t$-structure whose heart is closed under twisted Hall convolution.
        \end{cor}
        \begin{proof}
            Suppose that such a $t$-structure exists with heart $\mc{A}$. Fix a vertex $i \in Q_0$ without loops.
            Since the $t$-structure is bounded, $\mc{A}$ generates $\mc{C}_Q$ as a triangulated category. 
            For each $r \geq 0$, the thick subcategory $\mcC_{\epsilon_i, r}$ generated by $E_{i,r}$ is a direct summand of $\mcC_Q$.
            Consequently, some object of $\mc{A}$ has a nonzero projection onto this subcategory. Since every object in this thick subcategory is a finite direct sum of shifts of $E_{i,r}$ and $\mc{A}$ is closed under direct summands, it follows that there exist $a,b \in \Z$ such that $E_{i,0} [a]$ and $E_{i,1} [b]$ both belong to $\mc{A}$.

            By the computation in the proof of Proposition~\ref{prop:vertex_identities}, both $E_{i,0}[a] \star E_{i,1} [b] \cong \mcO_{\mcX_{2\epsilon_i}} [a+b]$ and $E_{i,1}[b] \star E_{i,0} [a] \cong \mcO_{\mcX_{2\epsilon_i}} [a+b-1]$ belong to $\mc{A}$. This is impossible because a heart cannot contain two consecutive shifts of the same nonzero object.
        \end{proof}

        \vspace{0.07in}

        Let $i < j$ and write $a = a_{ij}$ for the number of arrows $i \to j$. Our next goal is to compute a convolution of the form
        \[ E_{i,r} \star E_{j,s}. \]
        We work with dimension vector $\epsilon_i + \epsilon_j$. Set $\mcX = \mcX_{\epsilon_i + \epsilon_j}$. Note that
        \[ \mcX = [\A^a / \G_m^{\times 2}].\]
        The Hall stack $\mcX_{\epsilon_i, \epsilon_j}$ identifies with $[\{0\}/\G_m^{\times 2}]$.
        Indeed, we are considering subspaces $S_i = V_i = \C$ and $S_j = 0$. For each arrow $h : i \to j$, the incidence condition forces $A_h (\C) \subseteq 0$, so $A_h = 0$. Therefore, we can also identify $p : \mcX_{\epsilon_i, \epsilon_j} \to \mcX$ with the inclusion
        \[ p : [\{0\}/\G_m^{\times 2}] \hookrightarrow [\A^a / \G_m^{\times 2}].\]

        Each arrow $i \to j$ defines a universal morphism $\mcV_i \to \mcV_j$. Together these morphisms define a section
        \[ \sigma \in \Gamma (\mcX_{\epsilon_i + \epsilon_j}, M \otimes \mcV_i^{\vee} \otimes \mcV_j), \]
        where $M = M_{ij}$ is the vector space with basis indexed by the arrows $i \to j$.
        Let $k_{\sigma} : Z_{\sigma} \hookrightarrow \mcX$ denote the inclusion of the zero locus of $\sigma$. After pulling back along the atlas $\A^a \to [\A^a / \G_m^{\times 2}]$, the section $\sigma$ is identified with the tuple of coordinate functions $(x_1, \ldots, x_a)$. These form a regular sequence, so $\sigma$ is regular. By construction, $Z_{\sigma} = [\{0\}/\G_m^{\times 2}]$ and, under this identification, $k_{\sigma} = p$. Now consider the $\G_m^{\times 2}$-equivariant Koszul resolution of $p_* \mcO_{\mcX_{\epsilon_i, \epsilon_j}}$ associated with $\sigma$,
        \begin{equation}\label{eq:gen_koszul_resolution_1}
            0 \to \bigwedge^a M^{\vee} \otimes (\mcV_i^{\vee} \otimes \mcV_j)^{-a} \to \ldots \to \bigwedge^2 M^{\vee} \otimes (\mcV_i^{\vee} \otimes \mcV_j)^{-2} \to M^{\vee} \otimes \mcV_i \otimes \mcV_j^{\vee} \to \mcO_{\mcX_{\epsilon_i + \epsilon_j}} \to p_* \mcO_{\mcX_{\epsilon_i, \epsilon_j}} \to 0,
        \end{equation}
        which is an exact sequence since $\sigma$ is regular. Tensoring this sequence with $\mcV_i^{\otimes r} \otimes \mcV_j^{\otimes s+a}$ yields an exact sequence
        \begin{equation}\label{eq:gen_koszul_resolution_2}
            \begin{aligned}
            0 \to \bigwedge^a M^{\vee} \otimes \mcV_i^{ \otimes r+a} \otimes \mcV_j^{\otimes s} \to \ldots \to \bigwedge^2 M^{\vee} \otimes &\mcV_i^{\otimes r+2} \otimes \mcV_j^{\otimes s+a-2} \to M^{\vee} \otimes \mcV_i^{\otimes r+1} \otimes \mcV_j^{\otimes s+a-1} \\ &\to \mcV_i^{\otimes r} \otimes \mcV_j^{\otimes s+a}  \to p_* p^* \left( \mcV_i^{\otimes r} \otimes \mcV_j^{\otimes s+a}  \right) \to 0.
        \end{aligned}
        \end{equation}

        \begin{lem}\label{lem:single_arrow_convs_new}
            With the notation above, for all $r,s \geq 0$, we have 
            \[ p_* p^* \left( \mcV_i^{\otimes r} \otimes \mcV_j^{\otimes s+a}  \right) \cong E_{i,r} \star E_{j,s} \qquad\text{and}\qquad E_{j,s} \star E_{i,r} \cong \mcV_i^{\otimes r} \otimes \mcV_j^{\otimes s} .\]
        \end{lem}
        \begin{proof}
            For the first isomorphism, the Hall correspondence takes the form
            \[ 
            \begin{tikzcd}
            B\G_m \times B\G_m & B\G_m \times B\G_m \arrow[l, "\sim", "q"'] \arrow[r, "p"] & {[\A^a / \G_m^{\times 2}]}.
            \end{tikzcd}
            \]
            Note that $q^* (E_{i,r} \boxtimes E_{j,s}) \cong p^* \left( \mcV_i^{\otimes r} \otimes \mcV_j^{\otimes s}  \right)$. 
            The Hall twist is given by $\mcL_{\epsilon_i, \epsilon_j} \cong p^* \mcV_j^{\otimes a} $, since $\chi_Q (\epsilon_i, \epsilon_j) = -a$. Therefore,
            \[  E_{i,r} \star E_{j,s} \cong p_* ( p^* (\mcV_i^{\otimes r} \otimes \mcV_j^{\otimes s}) \otimes p^* \mcV_j^{\otimes a}) \cong p_* p^* (\mcV_i^{\otimes r} \otimes \mcV_j^{\otimes s+a}). \]

            For the second isomorphism, observe that every family $V$ in $\mcX_{\epsilon_i + \epsilon_j}$ fits into a canonical short exact sequence of quiver representations
            \[ 0 \to (0 \to V_j) \to V \to (V_i \to 0) \to 0. \]
            It follows that the projection $p : \mcX_{\epsilon_j, \epsilon_i} \to \mcX$ is an isomorphism.
            Under this identification, 
            \[ q^* (E_{j,s} \boxtimes E_{i,r}) \cong \mcV_j^{\otimes s} \otimes \mcV_i^{\otimes r}. \]
            The Hall twist is trivial since there are no arrows $j \to i$, so $\chi_Q (\epsilon_j , \epsilon_i ) = 0$.
            Therefore, 
            \[ E_{j,s} \star E_{i,r} \cong p_* (\mcV_j^{\otimes s} \otimes \mcV_i^{\otimes r}) \cong \mcV_j^{\otimes s} \otimes \mcV_i^{\otimes r}. \]
        \end{proof}
        
        \begin{prop}\label{prop:arrow_identities}
            For $i < j$ and $r, s \geq 0$, there is an exact sequence of coherent sheaves
            \[ 0 \to K_a \to \ldots \to K_1 \to K_0 \to E_{i,r} \star E_{j,s} \to 0, \]
            where 
            \[ K_k = \bigwedge^k M^{\vee} \otimes (E_{j,s+a-k} \star E_{i,r+k}). \]
        \end{prop}
        \begin{proof}
            This follows immediately from the exact sequence \eqref{eq:gen_koszul_resolution_2} after substituting the identifications from Lemma~\ref{lem:single_arrow_convs_new}.
        \end{proof}

        Together, Propositions~\ref{prop:vertex_identities} and \ref{prop:arrow_identities} yield Theorem~\ref{thm:cat_vertex_and_edge_relations}.

        \vspace{0.07in}

        We conclude with an application, where we provide a proof for a well-known integral presentation of the CoHA.
        We show that the Schur bundles $\mcE_{\lambda}$ provide a categorified analogue of a PBW basis for $\mcH_Q$.
        As a consequence, $\mcC_Q$ is generated as a thick monoidal category by the subcategories $\mcC_{\epsilon_i}$ for $i \in Q_0$.

        \begin{prop}\label{prop:cat_PBW}
            Fix $d \in \N^{Q_0}$ and let $\lambda = (\lambda^{(i)})$ be a collection of partitions satisfying $\ell (\lambda^{(i)}) \leq d_i$. Pad each partition $\lambda^{(i)}$ with zeros to length $d_i$.
            Define
            \[ B_i = E_{i, r_{i,1}} \star \ldots \star E_{i, r_{i, d_i}}, \qquad\text{where}\qquad r_{i,k} = \lambda_{d_i + 1 - k}^{(i)} + k -1.  \]
            By convention, we declare $B_i$ to be the monoidal unit whenever $d_i = 0$.
            There is then an isomorphism
            \[ \mcE_{\lambda} \cong B_{\abs{Q_0}} \star B_{\abs{Q_0}-1} \star \ldots \star B_1. \]
        \end{prop}
        \begin{proof}
            Applying the argument of Proposition~\ref{prop:vertex_identities} with the generalized $A_1$ calculation \eqref{eq:gen_A1_relations}, we obtain $B_i \cong \bbS_{\lambda^{(i)}} \C^{d_i}$ in $\mcC_{d_i \epsilon_i}$.

            To compute the convolution of the sheaves $B_i$, we generalize the observation made in dimension $\epsilon_i + \epsilon_j$. 
            Suppose that $d,e$ are dimension vectors with disjoint supports such that there are no arrows from $\operatorname{supp} (d)$ to $\operatorname{supp} (e)$. 
            Then every representation $V$ of dimension $d+e$ admits a unique subrepresentation of dimension $d$. As a result, $p  : \mcX_{d,e} \to \mcX_{d+e}$ is an isomorphism. Moreover, for every $j$ with $e_j \neq 0$,
            \[ \chi_Q (d, \epsilon_j) = d_j - \sum_{h : i \to j} d_i = 0. \]
            As a consequence, the Hall twist is trivial. Under the identification given by $p$, we have $\mcF \star \mcG \cong q^* (\mcF \boxtimes \mcG)$.

            We can apply this observation inductively to compute the product $B_{\abs{Q_0}} \star \ldots \star B_1$. 
            Indeed, our ordering of the vertices ensures that there are no arrows from a vertex $j > i$ to $i$. Since the pullback along $q$ identifies the tautological bundles on each factor with the corresponding tautological bundles on $\mcX_{d+e}$, we obtain
            \[ B_{\abs{Q_0}} \star \ldots \star B_1 \cong \bigotimes_{i \in Q_0} \bbS_{\lambda^{(i)}} \mcV_i \cong \mcE_{\lambda}. \]
        \end{proof}

        \begin{cor}\label{cor:presentation}
            The CoHA $\mcH_Q$ admits a ring presentation with generators $u_{i,r}$ for $i \in Q_0$ and $r \geq 0$, subject to the relations
            \begin{align*}
            u_{i,r}^2 &= 0,  \\
            u_{i,r} u_{i,s} &= -u_{i,s} u_{i,r} & (r < s), \\
            u_{i,r} u_{j,s} &= \sum_{m =0}^{a_{ij}} (-1)^m \binom{a_{ij}}{m} u_{j,s+a_{ij}-m} u_{i,r+m} & (i < j) .
        \end{align*}
        For $d \in \N^{Q_0}$, put $\tilde{u}_i = 1$ if $d_i = 0$. For $d_i > 0$, define
        \[ \tilde{u}_i = u_{i, r_{i,1}} \ldots u_{i, r_{i, d_i}}, \qquad 0 \leq r_{i,1} < \ldots < r_{i, d_i}. \]
        As $d$ and the strictly increasing $r$-sequences vary, the ordered monomials $\tilde{u}_{\abs{Q_0}} \ldots \tilde{u}_1$ form a $\Z$-basis of $\mcH_Q$.
        \end{cor}
        \begin{proof}
            Let $A$ be the ring defined by the above generators and relations. By Theorem~\ref{thm:cat_vertex_and_edge_relations}, there is a ring homomorphism
            \begin{equation}\label{eq:presentation_1}
                A \to K_0 (\mcC_Q), \qquad u_{i,r} \mapsto [E_{i,r}].
            \end{equation}
            The arrow relations (Proposition~\ref{prop:arrow_identities}) allow us to arrange the vertex indices in weakly decreasing order, since each application reduces the number of out-of-order pairs by one.
            The vertex relations (Proposition~\ref{prop:vertex_identities}) then allow us to arrange the $r$-subscripts within each vertex block in strictly increasing order, up to sign. A repeated exponent in one of the vertex blocks gives zero. As a result, the ordered monomials span $A$ over $\Z$.

            By Proposition~\ref{prop:cat_PBW}, the ordered monomials are mapped bijectively onto the Schur bundle classes. The latter form a $\Z$-basis of $K_0 (\mcC_Q)$ by Lemma~\ref{lem:kernel_obstruction}. Hence \eqref{eq:presentation_1} is an isomorphism. The claim then follows from Theorem~\ref{thm:main}.
        \end{proof}

\noindent 

\bibliographystyle{alpha}
\bibliography{bibliography}

\end{document}